\documentclass[11pt,a4paper]{article}
\usepackage[T1]{fontenc}
\usepackage[utf8]{inputenc}
\usepackage{lmodern,microtype,amsmath,amssymb,amsthm,mathtools,booktabs,array}
\usepackage[margin=29mm]{geometry}
\usepackage{xcolor,graphicx,tikz,pgfplots}
\pgfplotsset{compat=1.18}
\usepackage{enumitem,flafter,needspace}
\usepackage[section]{placeins}
\usepackage[colorlinks=true,linkcolor=blue!55!black,citecolor=blue!55!black,urlcolor=blue!55!black]{hyperref}
\setlist{itemsep=2pt,topsep=4pt}
\numberwithin{equation}{section}
\newtheorem{theorem}{Theorem}[section]
\newtheorem{lemma}[theorem]{Lemma}
\newtheorem{proposition}[theorem]{Proposition}
\newtheorem{corollary}[theorem]{Corollary}
\theoremstyle{definition}

\theoremstyle{remark}

\newcommand{\N}{\mathbb N}

\newcommand{\1}{\mathbf 1}
\newcommand{\eps}{\varepsilon}
\newcommand{\norm}[1]{\left\lVert #1\right\rVert_\infty}

\title{General Initial Words and Positive Perturbations\\
of Hofstadter Recursions:\\[.25em]
Gaussian Profiles and Exact Tail Stability}
\author{Marco Mantovanelli\\[.35em]
\small\href{mailto:Marco@Mantovanelli.de}{\texttt{Marco@Mantovanelli.de}}\\[-.1em]
\small\href{https://orcid.org/0009-0002-0631-293X}{ORCID: 0009-0002-0631-293X}}
\date{}
\hypersetup{pdftitle={General Initial Words and Positive Perturbations of Hofstadter Recursions: Gaussian Profiles and Exact Tail Stability},pdfauthor={Marco Mantovanelli}}
\begin{document}
\maketitle
\begin{abstract}
We study how finite initial data determine the large-scale profiles of
Hofstadter recursions with alternating forcing. For delays $(3,6)$, every
balanced binary word beginning in zero and ending in one defines a global
positive solution. Its maximal groups of excursions with the same sign
become primitive after at most three word transformations, and their
normalized heights converge uniformly to signed copies of the Gaussian
isoperimetric profile. The ordered group widths classify the limits;
every odd-length list of positive integer widths occurs. With the last
six prescribed values held fixed, a finite graph characterizes changes
of the remaining prefix that leave the entire generated tail unchanged.

We then prove global continuation and Gaussian convergence after a
single positive change for every admissible word ending in $01$.
The change induces an explicit affine law for the arch widths and
precludes eventual equality with any integer translate of a canonical
word solution. The Gaussian proof accommodates persistent boundary
surgeries by a comparison with summable buffers. For delays $(1,2)$,
general initial words instead obey a modulo-three restriction on their
widths, and a positive change in the known odd-arch family enters an
explicit translated word solution, removing two arches. Thus exact
tail stability, exact recapture, and Gaussian universality describe
distinct responses to finite changes of initial data.
\end{abstract}


\smallskip
\noindent\textbf{Supplementary material.}
Reproducibility archive:
\href{https://doi.org/10.5281/zenodo.24091046}{doi:10.5281/zenodo.24091046}.

\section{Introduction}
In a nested recurrence, changing an initial value can change more than
a later summand: it can change which summand is read. This makes initial
conditions unusually consequential. Even when two solutions have the
same first-order growth, their fluctuations may retain quite different
patterns. The question addressed here is how much of that pattern can
be read from a finite word, and what survives when a single prescribed
value is increased.

We consider
\begin{equation}\label{eq:delayfamily}
 q(n)=q\bigl(n-q(n-d)\bigr)+q\bigl(n-q(n-2d)\bigr)-(-1)^n,
 \qquad d\in\{1,3\}.
\end{equation}
A positive prefix is prescribed, and the equation is imposed only
after its last index. Every recursive parent is required to lie in
$\{1,\ldots,n-1\}$; no values at nonpositive indices are supplied.
The recurrence start is therefore part of the initial-value problem.
Two identical edits can have different effects if that start is changed.

The underlying word construction turns residue subsequences into
prefix counts of binary words. The height of a word is its number of
zeros minus its number of ones. A typical long word consists of
alternating positive and negative excursions. On each persistent
excursion, the limiting shape is
\[
 J(x)=\varphi(\Phi^{-1}(x)),\qquad 0<x<1,\qquad J(0)=J(1)=0,
\]
where $\varphi$ and $\Phi$ are the standard normal density and
distribution function. The problem is deterministic: no randomization
of the initial word is involved. In particular, a Gaussian profile here
is not a central limit theorem for values of $q$.

\subsection{From prescribed recipes to arbitrary words}
For $d=3$, earlier constructions prescribe special finite concatenations
of elementary words \cite{delayed}. We remove this restriction.
Every balanced word $U$ of length $2M$ beginning in zero and ending
in one gives a global sequence $Q_U$, when its word-defined prefix is
prescribed through $H_M=24M+5$.

The relevant seed invariant is slightly coarser than its excursion
decomposition. Consecutive excursions with the same sign must first
be merged. If their semilengths are
$\boldsymbol a=(a_0,\ldots,a_{R-1})$, then $R$ is odd and
$\sum_i a_i=M$. After at most three transformations, each group is a
single primitive signed arch. Its limiting profile on
$B_i/M\le x\le(B_i+a_i)/M$, where $B_i=\sum_{j<i}a_j$, is
\[
 (-1)^i\frac{a_i}{M}J\left(\frac{Mx-B_i}{a_i}\right).
\]
All such integer signatures occur. Theorems~\ref{thm:existence},
\ref{thm:arches}, and~\ref{thm:gaussian} prove these assertions,
including a conservative explicit convergence modulus.
The maps themselves are injective: loss of seed shape in the limit
does not mean that two finite word orbits coalesce.

There is also an exact notion of stability before any normalization.
With the last six prescribed values fixed, equality of the complete
generated tail is equivalent to a finite system
$d_i+d_j=0$ for the changes $d_i$ of the prefix entries
(Theorem~\ref{thm:graph}). The system is a graph whose bipartite
components give all free parameters. Precisely $12M-3$ prescribed
coordinates are never read after $H_M$ and can be changed independently.

\subsection{A positive change that persists}
For any such $U$ ending in $01$, increase just the entry at
$24M-9$ by six. The resulting recursion remains global
(Theorem~\ref{thm:positivefamily}), but its word dynamics changes.
If $R\ge3$, the limiting width ratio becomes
\begin{equation}\label{eq:introwidth}
 (6a_0+1):(6a_1):\cdots:(6a_{R-2}):(6a_{R-1}-2).
\end{equation}
For example, $U=011001$ has three equal signed groups.
The change at $q(63)$ replaces their limiting ratio $1:1:1$
by $7:6:4$.
Section~\ref{sec:workedexample} follows this example from the
edited prefix through the exact word construction to its limiting profile.

The point of this theorem is the exact effect of one changed value,
uniformly over all words in the stated class. Arbitrary integer
widths already occur in the unmodified construction; the new feature
is a prescribed single-site transition with persistent defects.
The modified solution never becomes
any integer translate of a canonical word solution
(Corollary~\ref{cor:norecapture}). Sparse defects remain at arbitrarily
large indices.

Those defects also create the main analytical difficulty. The ordinary
Gaussian comparison cannot simply absorb an unsigned error near a zero
of its lower barrier. We separate the first and last sign groups,
retain the nonnegative height correction introduced by the word
surgery, and use barriers with summable buffers. This proves uniform
Gaussian convergence for the modified words and for all six residue
rows of the recursion (Theorem~\ref{thm:positiveGaussian}). In particular,
both the canonical and the positively changed solutions satisfy
$q(n)=n/2+O(n/\sqrt{\log n})$.

\subsection{The unit-delay comparison}
For $d=1$, every balanced word ending in one also gives a global
solution, but the width arithmetic changes. A reduced positive integer
ratio $(a_0,\ldots,a_{R-1})$ occurs precisely when
\[
 a_i\equiv(-1)^i a_0\pmod3,\qquad 3\nmid a_0.
\]
Here $R$ is again odd. This distinguishes the two delay systems even
though both have the same elementary limiting shape.

The positive edit in the odd-arch family $Q_p$ of \cite{odd}
has a different exact outcome. Increasing $Q_p(2p+2)$ by two
produces, after a finite bridge, the general-word solution with seed
\[
 V_p=0010011011(11010001)^{p-2}
\]
translated by $6p-8$ indices. The number of persistent arches falls
from $2p-1$ to $2p-3$, and their widths are $4:2:1:\cdots:2:1$
(one arch when $p=2$). Theorems~\ref{thm:positiveunit}
and~\ref{thm:positiveunitGaussian} prove the exact capture and its
Gaussian consequences. A sharp relative-error constant is determined
in Corollary~\ref{cor:positiveunitenvelope}.

\subsection{Relation to earlier work}
Hofstadter introduced the unforced $Q$ recurrence in
\cite{hofstadter}. Initial conditions have long been a source of
structured solutions of nested recurrences. Fox's study
\cite{fox} develops families for the unforced $Q$ recurrence from
parameterized initial data. Tree interpretations provide a second
important route to control: Jackson and Ruskey \cite{jacksonruskey}
relate meta-Fibonacci sequences to binary trees and compact codes.
These works establish the broader setting; the equations and initial
conventions studied here are different.

For alternating forcing, Cloitre \cite{cloitre} proves global
existence and fluctuations of order $n/\sqrt{\log n}$ for the
Mantovanelli--Hofstadter sequence with forcing $+(-1)^n$ and initial
values $1,1$. His odd-even word interleavings are the closest
combinatorial precursor. With the opposite forcing used here,
\cite{odd} constructs the unit-delay odd-arch family, while
\cite{delayed} develops delayed multi-arch solutions from dyadic
recipes and proves an effective Gaussian comparison.
We denote these two sources by [O] and [D] when specifying a
technical dependency.
Table~\ref{tab:resultsdependencies} summarizes the main conclusions
and separates the inherited tools from the additional arguments.

Three related papers concern transfers between recurrences.
The multi-arch lifts of \cite{lifts} use finite residue tables to
transport a known source solution, its profile, and its exact
statistics to larger delays. The off-ratio construction
\cite{offratio} changes the delay ratio and supplies a compatible
periodic forcing; its Gaussian shape is inherited from the source.
The residue-class theory of \cite{residuelifts} treats unforced
recurrences, interleaving, finite balance systems, and composition.
Those results already show that finite algebraic data can certify
infinite nested recurrences. Here the delays and forcing are fixed,
and the variable is the prescribed initial word or one entry of its
associated prefix.

The general delayed-word existence theorem extends the domain of
the core construction in [D]. Its proof uses the same strict maps
and core identities. The additional work is the stabilization of
arbitrary sign groups and the Gaussian initialization for arbitrary
Dyck seeds. The exponent $1/19$ in the effective bound is inherited
from [D]; the seed dependence is made explicit here.
The tail graph is a separate elementary observation: after fixing
the lag window, equality of the tail fixes every subsequent
recursive argument. This gives an exact finite test and the
explicit count of unread coordinates, rather than a classification
of arbitrary changes of the lag window.

The main new construction is the delayed positive single-site
family. Its global four-core description, permanent separation
from the canonical tails, and buffered Gaussian comparison account
for a change of word dynamics that persists at every scale.
For unit delays, the new step is the parameter-uniform bridge into
an explicit translated word orbit, together with the general-word
width classification. The resulting edited profiles are reflected
arrangements of elementary arches from [O]; their Gaussian limit
is inherited once the bridge has been proved.
The strict-map proofs and ordinary comparison are reproduced for
completeness, with their provenance specified in
Lemma~\ref{lem:strictmaps} and Appendix~\ref{app:comparison}.

The function $J$ is the Gaussian isoperimetric profile, familiar for
example from Bobkov's work \cite{bobkov}. Its role here follows from
the exact word-averaging identity and the relation $JJ''=-1$.
No isoperimetric inequality is invoked to deduce convergence.
Nor do the results classify all positive prefixes or resolve the
classical unforced $Q$ sequence.

\begin{table}[!htbp]
\centering
\small
\renewcommand{\arraystretch}{1.18}
\begin{tabular}{@{}>{\raggedright\arraybackslash}p{.17\textwidth}
                  >{\raggedright\arraybackslash}p{.32\textwidth}
                  >{\raggedright\arraybackslash}p{.45\textwidth}@{}}
\toprule
Problem & Earlier input & Additional conclusion and proof here\\
\midrule
General words, $(3,6)$
& [D]: strict maps, canonical core identities, ordinary Gaussian
comparison and exponent $1/19$.
& Global continuation for every admissible word; sign groups stabilize
in at most three steps; arbitrary-seed initialization gives the
ordered-width profile
(Theorems~\ref{thm:existence}, \ref{thm:arches}, \ref{thm:gaussian}).\\
Exact tail stability
& Canonical core clocks and backward-parent bounds from the word
construction; no Gaussian theorem is needed.
& A finite graph classifies prefix changes when the final six values
are fixed; exactly $12M-3$ coordinates are never read
(Theorems~\ref{thm:graph}, \ref{thm:unread}).\\
Positive edit, $(3,6)$
& [D]: ordinary word maps and signed transport.
& A four-core continuation, the affine width law, no canonical
recapture under any integer shift, and Gaussian convergence with
summable buffers
(Theorems~\ref{thm:positivefamily}, \ref{thm:positiveGaussian};
Corollaries~\ref{cor:positivewidths}, \ref{cor:norecapture}).\\
General words, $(1,2)$
& [O]: strict maps and shifted-height Gaussian comparison.
& Arbitrary-word initialization and the modulo-three classification
of reduced width ratios
(Theorems~\ref{thm:unitgeneral}, \ref{thm:unitGaussian};
Corollary~\ref{cor:unitratios}).\\
Positive edit, $(1,2)$
& [O]: the odd-arch family and the limits of its elementary words.
& A parameter-uniform finite bridge into an explicit translated word
orbit. Its Gaussian limit follows from the inherited elementary
limits and the new factorization
(Theorems~\ref{thm:positiveunit}, \ref{thm:positiveunitGaussian}).\\
\bottomrule
\end{tabular}
\caption{Results and dependencies. Here [O] is \cite{odd} and [D] is
\cite{delayed}. The lift papers \cite{lifts,offratio,residuelifts}
transfer solutions between recurrences; their relation to the present
fixed-equation initial-value problem is discussed above.}
\label{tab:resultsdependencies}
\end{table}

\section{General words and exact arch classification}\label{sec:general}
Throughout Sections~\ref{sec:general}--\ref{sec:positivegaussian}
the delays are $(3,6)$, so the equation is
\begin{equation}\label{eq:recurrence}
 q(n)=q\bigl(n-q(n-3)\bigr)+q\bigl(n-q(n-6)\bigr)-(-1)^n.
\end{equation}
\subsection{Strict word maps}
We use zero-based half-open slices: $P[a:b]$ contains positions
$a,\ldots,b-1$, and an omitted upper endpoint means the end of the word.
For a binary word $P$, positions start at zero. Let $o_P(t)$ and $z_P(t)$ count ones and zeros in its prefix of length $t$, and let $h_P(t)=z_P(t)-o_P(t)$. Heights between integer positions are interpolated linearly. A word is \emph{balanced} if its final height is zero, \emph{Dyck} if all heights are nonnegative, and a Dyck word is \emph{primitive} if all its internal heights are positive. A bar denotes bitwise complementation.

The strict machine $I_b(X,Y)$ starts in state $b\in\{0,1\}$, reads the next symbol from tape $X$ in state zero and from tape $Y$ in state one, and takes the emitted symbol as its next state. Premature exhaustion of a tape is forbidden. If $P^-$ deletes the final one of $P$, set
\begin{equation}\label{eq:maps}
 T_0(P)=I_0(P1,P^-),\qquad T_1(P)=I_1(P,P).
\end{equation}
The following identities and lemma are the strict-machine tools of \cite[Section~2]{delayed}; we include their proofs to specify the domain needed here. If $i,j$ are consumed tape lengths and $c$ is the last emitted bit, the state-count identity is
\begin{equation}\label{eq:heads}
 i=z+c-b,\qquad j=o+b-c.
\end{equation}
\begin{lemma}[Strict word maps and signed transport]\label{lem:strictmaps}
Let $P$ be balanced, begin in zero, and end in one. Both
$T_0(P)=I_0(P1,P^-)$ and $T_1(P)=I_1(P,P)$ are strict, have
length $2|P|$, and preserve balance and endpoint symbols.
They preserve Dyck words, and preserve primitivity when the
input is primitive of length at least four. Moreover, for balanced
words $P,R,S$ beginning in zero and ending in one, and $b\in\{0,1\}$,
\[
 T_b(P\overline R S)
 =T_b(P)\,\overline{T_{1-b}(R)}\,T_b(S).
\]
\end{lemma}
\begin{proof}
After a nonempty output prefix, write $i,j$ for the tape counters,
$z,o$ for its symbol counts, and $c$ for its last symbol. Counting
the states before and after each emission gives
\[
 i=z+c-b,\qquad j=o+b-c.
\]
Put $L=|P|$. In $T_0$, exhausting the zero tape while requesting
another zero-tape read would give $i=L+1$, $c=0$, and therefore
$z=L+1$, although the two tapes together contain only $L$ zeros.
Exhausting the one tape while requesting another one-tape read
would give $j=L-1$, $c=1$, and $o=L$: all input ones have already
been read. Since the other tape ends in one, it too is exhausted.
For $T_1$, the corresponding impossible zero-tape exhaustion gives
$i=L$, $c=0$, $z=L+1$; the one-tape exhaustion gives
$j=L$, $c=1$, $o=L$, and the same conclusion. Thus neither
machine can stop prematurely. Both input tapes together are
balanced and have length $2L$, so these properties hold for the
output. Its initial symbol is zero. Substitution of the final
counters into the displayed identities gives terminal state one.

At ordinary prefixes, the output height is $h_P(i)+h_P(j)$.
The only extra position is $i=L+1$ under $T_0$; then all zeros
have been emitted, and the output height is the number of symbols
still to be emitted. This proves Dyck preservation. If the parent
is primitive and an internal output height is zero, both ordinary
parent heights must be zero, so $i,j\in\{0,L\}$. A mixed choice
has $|i-j|=L$, whereas the counter identities at height zero give
$|i-j|\le2$. For $L\ge4$ this is impossible. Equal choices give
only the empty or complete output, and the extra-position case
has positive height until completion.

For signed transport first observe
\[
 I_0(0R,R[1:])=I_1(R,R):
\]
both machines emit an initial zero and then have identical states
and remaining tapes. Under $b=0$, the first segment consumes
$P1$ and $P^-$, borrowing the first one of $\overline R$.
The remaining middle tapes are $\overline R[1:]$ and
$1\overline R$ in state one. Complementation and tape exchange
give $I_0(0R,R[1:])$, hence the middle output
$\overline{T_1(R)}$. Both tapes then stand at the beginning of
$S$ in state zero, giving $T_0(S)$.
Under $b=1$, the first segment consumes $P$ from both tapes and
ends in state one. The middle segment consumes $\overline R$
without its final zero from the zero tape, and $\overline R0$
from the one tape, borrowing the initial zero of $S$.
Complementation and tape exchange give $T_0(R)$. The remaining
tapes are $0S,S[1:]$ in state zero, which give $T_1(S)$ by the
displayed identity. Every segment is strict by the domain argument
already proved, including each explicitly borrowed symbol.
\end{proof}

\subsection{The two cores and global continuation}
Fix any balanced seed $U_1$ with first bit zero, last bit one, and length $2M$. Define
\begin{equation}\label{eq:orbit}
\begin{gathered}
 U_{k+1}=T_{b_k}(U_k),\qquad b_k=\begin{cases}0&k\text{ odd},\\1&k\text{ even},\end{cases}\\
 L_k=M2^k,\quad A_k=L_k/2,\quad
 \delta_k=\left\lfloor\frac{k-1}{2}\right\rfloor,\quad s_k=L_k-\delta_k.
\end{gathered}
\end{equation}
Define two cores by $F(m)=G(m)=\lfloor m/2\rfloor$ for $1\le m<2M$ and, writing $o=o_{U_k}$ and $z=z_{U_k}$, by
\begin{align}
 F(s_k+t)&=A_k+o(t),&G(s_k+t)&=A_k+z(t)
 &&(k\text{ odd},\ 0\le t\le L_k),\label{eq:oddcores}\\
 F(s_k+t)&=A_k+z(t),&G(s_k+t)&=A_k+o(t+1)
 &&(k\text{ even},\ 0\le t<L_k).\label{eq:evencores}
\end{align}
Shared endpoints agree. Finally prescribe $Q_U(1)=1$ and use
\begin{equation}\label{eq:reconstruction}
\begin{array}{c|c|c}
r&Q_U(6m+r)&\text{range}\\\hline
0&6G(m)+1&m\ge1\\
1&6F(m+2)-1&m\ge1\\
2&6G(m+1)+1&m\ge0\\
3&6F(m+1)+3&m\ge0\\
4&6G(m+2)-3&m\ge0\\
5&6F(m+2)-1&m\ge0
\end{array}
\end{equation}

\begin{theorem}[General initial-word existence]\label{thm:existence}
Every seed described above defines an infinite positive odd sequence $Q_U$ by
\eqref{eq:orbit}--\eqref{eq:reconstruction}. It satisfies
\[
1\le Q_U(n)\le n,\qquad Q_U(n+6)-Q_U(n)\in\{0,6\}\quad(n\ge2).
\]
Every positive odd value is attained, each with finite multiplicity. Equation~\eqref{eq:recurrence} holds for every $n\ge24M+6$, with positive, strictly backward parents. Consequently, prescribing the complete prefix through
\begin{equation}\label{eq:H}
 H_M=24M+5
\end{equation}
and then applying the recurrence generates exactly $Q_U$.
\end{theorem}

\begin{proof}
The cores have increments in $\{0,1\}$, including joins: the initial join takes $M-1$ to $M$, and $s_{k+1}-s_k=L_k-\1_{k\text{ even}}$. Their boundary values $F(s_k)=G(s_k)=A_k$ tend to infinity. Their first values are
\[
F(1)=G(1)=0,\quad F(2)=G(2)=1,\quad F(3)=1.
\]
Thus $1\le F(m),G(m)\le m-1$ for $m\ge2$ and $F(m)\le m-2$ for $m\ge3$.

The core calculation extends \cite[Lemma~3.3]{delayed}. We give the word identities and the block substitutions, since their independence of the seed is essential. Let $P=U_{k-1}$ have length $\ell$, put $p(u)=o_P(u)$, and let $o(t),z(t)$ be child counts. For an odd child, $T_1(P)$ gives
\begin{align*}
o(t)&=p(z(t-1))+p(o(t-1)+1),\\
o(t-1)&=p(z(t)-1)+p(o(t-1)+1).
\end{align*}
For an even child, $T_0(P)$ gives, with $\widehat p(u)=p(u)$
for $0\le u\le\ell$ and $\widehat p(\ell+1)=p(\ell)+1$,
\begin{align*}
o(t)&=\widehat p(z(t-1)+1)+p(o(t-1)),\\
o(t-1)&=p(z(t))+p(o(t-1)).
\end{align*}
They follow by counting consumed ones before and after each emission using~\eqref{eq:heads}. When a one is emitted from the one tape, the zero tape is parked immediately after a one; this gives the second identity of each pair. The initial output zero avoids a negative prefix-count argument.

Substitution of the core definitions gives, for every $m>4M$,
\begin{align}
F(m)&=G(m-G(m-1))+G(m-F(m-1)-1),\label{eq:Frec}\\
G(m)&=F(m-F(m))+F(m+1-G(m-1)).\label{eq:Grec}
\end{align}
Assign each shared endpoint to the block on its left and write
$m=s_k+t$, where
$1\le t\le L_k-\mathbf1_{\{k\ {\rm even}\}}$ and $k\ge2$.
This covers exactly $m>4M$. Put $P=U_{k-1}$,
$\ell=|P|$, $s'=s_{k-1}$, and $p(u)=o_P(u)$.
The clocks satisfy $s_k-\ell=s'-1$ for odd $k$, and
$s_k-\ell=s'$ for even $k$.
Relative to $s'$, the two arguments of the $F$ equation and
the two arguments of the $G$ equation are respectively
\[
\begin{array}{c|cc|cc}
 &m-G(m-1)&m-F(m-1)-1&m-F(m)&m+1-G(m-1)\\\hline
k\text{ odd}&o(t-1)&z(t-1)-1&z(t)-1&o(t-1)+1\\
k\text{ even}&z(t)&o(t-1)&o(t)&z(t)+1
\end{array}
\]
(each entry in the body is a coordinate relative to $s'$).

For odd $k$, the even parent has
$G(s'+u)=\ell/2+p(u+1)$ on $-1\le u\le\ell-1$ and
$F(s'+u)=\ell/2+u-p(u)$ on $0\le u\le\ell$.
The first endpoint extension follows from the preceding terminal
one, giving $G(s'-1)=G(s')=\ell/2$.
The second follows from the child's initial zero:
$F(s'+\ell)=F(s_k+1)=\ell$.
The two right-hand sides therefore become
\[
\begin{split}
\ell+p(o(t-1)+1)+p(z(t-1))&=\ell+o(t)=F(m),\\
\ell+z(t)+o(t-1)-p(z(t)-1)-p(o(t-1)+1)
 &=\ell+z(t)=G(m).
\end{split}
\]
Here the two $T_1$ count identities were used in order.

For even $k$, the odd parent has
$G(s'+u)=\ell/2+u-p(u)$ on $[0,\ell]$ and
$F(s'+u)=\ell/2+\widehat p(u)$ on $[0,\ell+1]$,
where $\widehat p(\ell+1)=p(\ell)+1$.
The extension is again an actual word-defined value:
$F(s'+\ell+1)=F(s_k+1)=\ell+1$.
The two right-hand sides become
\[
\begin{split}
\ell+z(t)+o(t-1)-p(z(t))-p(o(t-1))
 &=\ell+z(t)=F(m),\\
\ell+p(o(t))+\widehat p(z(t)+1)
 &=\ell+o(t+1)=G(m).
\end{split}
\]
The second $T_0$ count identity is used in the first line and
the first identity at $t+1$ in the second. Here $t+1\le2\ell$,
including the terminal shared endpoint. All extensions were
obtained from the word construction before either core equation
was used; no recurrence is assumed in this calculation.

The core bounds show all four arguments in~\eqref{eq:Frec}--\eqref{eq:Grec} belong to $[1,m-1]$; for the last one use $G(m-1)\ge G(4M)=2M\ge2$.

The six reconstruction rows give positivity, oddness and the bound $Q_U(n)\le n$; the row $r=1$ uses $F(m+2)\le m$. They also give the six-step law. Each nondecreasing, unbounded core with increments zero or one attains every nonnegative value finitely often. Rows $r=0,3,5$ cover all positive odd residue classes modulo six.

For $n=6m+r\ge24M+6$, put $a=n-Q_U(n-3)$ and $b=n-Q_U(n-6)$. The bounds already proved give $3\le a<n$ and $6\le b<n$, before either core identity is used. Substitution of the six rows reduces the recurrence to the following identities:
\[
\begin{array}{c|c|c}
r&Q_U(a)+Q_U(b)-(-1)^r&\text{core identity used}\\\hline
0&6G(m)+1&\eqref{eq:Grec}\text{ at }m\\
1&6F(m+2)-1&\eqref{eq:Frec}\text{ at }m+2\\
2&6G(m+1)+1&\eqref{eq:Grec}\text{ at }m+1\\
3&6F(m+1)+3&\eqref{eq:Frec}\text{ at }m+1\\
4&6G(m+2)-3&\eqref{eq:Grec}\text{ at }m+2\\
5&6F(m+2)-1&\eqref{eq:Frec}\text{ at }m+2
\end{array}
\]
All these core indices exceed $4M$. This proves the recurrence. Strict backward evaluation gives uniqueness by induction.
\end{proof}

\subsection{Sign groups and arbitrary integer widths}
Cut a balanced word beginning in zero and ending in one at every zero
of its height. Each resulting primitive excursion has a sign. Merge consecutive excursions with the same sign into a maximal group. The first and last signs are positive, so there are an odd number $R$ of groups. The seed has a unique expression
\begin{equation}\label{eq:groups}
 U_1=P_0\overline{P_1}P_2\cdots\overline{P_{R-2}}P_{R-1},
 \qquad |P_i|=2a_i,\quad a_i\in\N,\quad \sum_i a_i=M,
\end{equation}
where each $P_i$ is Dyck but need not be primitive. Write $B_i=\sum_{j<i}a_j$ and $B_R=M$. We call $(a_0,\ldots,a_{R-1})$ the \emph{sign-group signature}.

\begin{lemma}[Primitivity after a bounded transient]\label{lem:primitive}
For any nonempty Dyck word $P$, the word $T_0(T_1(P))$ is primitive. Under either alternating choice of initial phase, all iterates from level $k=4$ onward are primitive.
\end{lemma}
\begin{proof}
At an internal zero of a Dyck output, the last bit is one. For $T_1$, equation~\eqref{eq:heads} therefore gives $i=j=t/2$. Height additivity shows that the parent position $t/2$ is a zero. Conversely, at a parent zero $s$, the balanced prefix is consumed by $I_1$ on both tapes, returning to state one, and creates a child zero at $2s$. Thus the zero positions of $T_1(P)$ are exactly twice the zero positions of $P$; distinct such positions are at least four apart.

At an ordinary internal zero of $T_0(R)$, the same counter identity gives $i-j=2$, while height additivity requires two zeros of the Dyck parent $R$ at these positions. This cannot occur for $R=T_1(P)$. The exceptional parent access at $|R|+1$ has child height equal to the number of remaining output symbols and is positive internally. Hence $T_0(T_1(P))$ is primitive. An alternating sequence contains these two consecutive maps within its first three transformations. Their output has length at least eight; subsequent primitivity follows from Lemma~\ref{lem:strictmaps}.
\end{proof}

The signed-transport identity from Lemma~\ref{lem:strictmaps} is
\begin{equation}\label{eq:transport}
 T_b(P\overline R S)=T_b(P)\,\overline{T_{1-b}(R)}\,T_b(S).
\end{equation}
Its hypotheses are balance and endpoint symbols, so it applies to~\eqref{eq:groups}. It follows that group $i$ evolves with phase $b_k$ when $i$ is even and phase $1-b_k$ when $i$ is odd.

\begin{theorem}[Exact eventual arch classification]\label{thm:arches}
For every seed $U_1$ and every $k\ge4$, the complete zero set of $h_{U_k}$ is
\[
 \{2^k B_i:0\le i\le R\}.
\]
There are exactly $R$ primitive signed arches, with signs $(-1)^i$ and widths $2^k a_i$. Every odd-length list of positive integers occurs as a sign-group signature.
\end{theorem}
\begin{proof}
Repeated signed transport preserves the group joins and doubles every group length. Lemma~\ref{lem:primitive} removes all internal zeros inside every group by level four. Conversely, for any desired signature choose $P_i=0^{a_i}1^{a_i}$ in~\eqref{eq:groups}.
\end{proof}

An immediate distinction is that $010101$ has signature $(3)$, whereas $011001$ has signature $(1,1,1)$. The first has three touching positive excursions initially, which become one primitive positive arch. The second has three alternating signs, which remain three separate arches. The invariant is the maximal sign grouping, rather than the initial number of zero returns.

\section{A Gaussian limit for every Dyck seed}\label{sec:gaussian}
Let $P_1$ be a nonempty Dyck word of length $2a$, $a\ge1$, and iterate either alternating phase. Put
\[
 L_k=a2^k,\qquad u_k(x)=L_k^{-1}h_{P_k}(L_kx),\qquad
 J(x)=\varphi(\Phi^{-1}(x)),\quad J(0)=J(1)=0.
\]
The identities $J'= -\Phi^{-1}$ and $JJ''=-1$ hold in $(0,1)$.

\begin{lemma}[Seed-dependent comparison initialization]\label{lem:init}
Set $L_4=16a$ and
\begin{equation}\label{eq:cseed}
 c_a=(2L_4^2+16\pi^2)^{-1/2}.
\end{equation}
At every word-grid point, for all $k\ge4$,
\begin{equation}\label{eq:sandwich}
 \frac{c_a\sin(\pi x)}{\sqrt k}\le u_k(x)\le\frac1{\sqrt k}.
\end{equation}
No symmetry of the seed is required.
\end{lemma}
\begin{proof}
Every Dyck path satisfies $h(t)^2\le t(L-t)$. The parabolic comparison in \cite[Lemma~5.1]{delayed} carries a coefficient $C$ to $C/(1+C)$ under $T_0$ and to at most $C$ under $T_1$.
Indeed, if $h_P(v)^2\le C v(L-v)$, height additivity and
Cauchy--Schwarz give at ordinary heads $i+j=t$
\[
 H^2\le2C\{i(L-i)+j(L-j)\}
       =C\{t(2L-t)-(i-j)^2\}.
\]
For $T_0$, $i-j=H+2c\ge H$; for $T_1$, discard the square.
At the external head $i=L+1$, one has
$H=2L-t$, $j=L-H-1$, and $h_P(j)=H+1$.
For $H>0$ the parent bound yields
$H+1\le C(L-H-1)$ and hence
$H(1+2C)\le2CL$, exactly the required child inequality.
The case $H=0$ is immediate. Starting from $C=1$ gives
\[
 u_k(x)^2\le\frac{x(1-x)}{1+\lfloor(k-1)/2\rfloor}\le\frac1k.
\]
By Lemma~\ref{lem:primitive}, the level-four heights are at least one on the internal grid. Set $\alpha_4=1/L_4$ and
\[
 \alpha_{k+1}=\alpha_k\cos\bigl(\pi(\alpha_k+L_k^{-1})\bigr).
\]
The exact height identity, valid for either map, is
\begin{equation}\label{eq:average}
 y=u_{k+1}(x)=\frac{u_k(x+y+e)+u_k(x-y-e)}2,
 \qquad |e|\le L_k^{-1}.
\end{equation}
For the appended-parent access under $T_0$, assign
$u_k(1+L_k^{-1})=-L_k^{-1}$; this is the height of the appended
one, not an extrapolated zero value.
At ordinary parent points, sine addition shows that a child failure of $u_{k+1}\ge\alpha_{k+1}\sin(\pi x)$ contradicts the parent bound: in the failure range $|y+e|\le\alpha_k+L_k^{-1}$. At the sole external-parent case, $y=1-x\ge\sin(\pi x)/\pi$, so failure is again impossible. This proves the sine lower bound by induction.

Since $\alpha_k+L_k^{-1}\le2/L_4\le1/8$, putting $b_k=\alpha_k^{-2}$ gives the conservative estimate
\[
 b_{k+1}\le(1+8\pi^2L_k^{-2})b_k+8\pi^2.
\]
The product of the multiplicative factors from level four onward is at most
$\exp(32\pi^2/(3L_4^2))\le\exp(\pi^2/24)<2$. Hence
$b_k\le2L_4^2+16\pi^2(k-4)\le k/c_a^2$, which proves~\eqref{eq:sandwich}.
\end{proof}

\begin{theorem}[Uniform Gaussian universality with a computable modulus]\label{thm:gaussian}
For either alternating phase and every nonempty Dyck seed of length $2a$,
\[
 \norm{\sqrt k\,u_k-J}\longrightarrow0.
\]
More explicitly, for $0<\eps\le1/4$,
\begin{equation}\label{eq:modulus}
 k\ge 2^{37}c_a^{-8}\eps^{-19}
 \quad\Longrightarrow\quad
 \norm{\sqrt k\,u_k-J}\le6\eps.
\end{equation}
In particular the error is $O_a(k^{-1/19})$, uniformly over all Dyck seeds of that fixed length and over the two starting phases.
\end{theorem}
\begin{proof}
Use the barriers $f_\eta,g_\eta$ of Appendix~\ref{app:comparison}, reproduced from \cite[Section~5.3]{delayed}. On $[0,1]$ they satisfy
\[
 f_\eta\ge\eta/2,\quad f_\eta\le1,\quad (g_\eta)_+\le1,
 \quad\operatorname{supp}(g_\eta)_+\subseteq[\eta,1-\eta],
\]
and
\[
 \norm{f_\eta-J}\le3\sqrt\eta,\qquad
 \norm{(g_\eta)_+-J}\le3\sqrt\eta.
\]
For clarity, $f_\eta(x)=(1+2\eta)J((x+\eta)/(1+2\eta))$ on its extended domain. The lower barrier is $sJ((x-2\eta)/s)$, $s=1-4\eta$, between $x_\eta=2\eta+s\eta$ and $1-x_\eta$, with the two tangent lines continued to the endpoints and beyond.

The one-step comparison in Lemma~\ref{lem:rate-step} applies to any Dyck parent satisfying~\eqref{eq:average}. Its hypotheses are precisely the averaging identity, the bound $|e|\le1/L$, nonnegative child heights, and the stated exceptional-parent rule. In particular, its length condition is $L\ge D^3$. For
\[
 D\ge D_0=2^{30}\eps^{-2}\eta^{-4},\qquad L_k\ge D^3,
\]
it propagates the upper barrier $(1+\eps)f_\eta/\sqrt D$ and lower barrier $(1-\eps)g_\eta/\sqrt D$ to the corresponding denominator $D+1$.

Set $c=c_a$, $\eta=\eps^2$, and choose
\[
 K=\left\lceil2^{36}c^{-6}\eps^{-2}\eta^{-6}\right\rceil,
 \qquad D_+=\frac{\eta^2K}{16},\qquad D_-=\frac{K}{4c^2\eta^2}.
\]
At level $K$, the upper comparison follows from $f_\eta\ge\eta/2$ and $u_K\le1/\sqrt K$. On the positive support of $g_\eta$, the inequality $\sin(\pi x)\ge2\eta$ gives the lower comparison from Lemma~\ref{lem:init}; elsewhere it follows from nonnegativity.

Both denominators exceed $D_0$, and $D_+\ge4D_0$. Also $D_-\ge D_+$. The chosen $K$ implies $\log_2(c^{-1})\le(\log_2K)/6$ and $\log_2(\eta^{-1})\le(\log_2K)/6$, so
$3\log_2D_-\le5\log_2K\le K$. Thus $L_K\ge2^K\ge D_-^3$. For $D\ge4$, $2D^3\ge(D+1)^3$, so the length condition persists. Iteration yields
\[
 \frac{(1-\eps)g_\eta}{\sqrt{k-K+D_-}}
 \le u_k\le
 \frac{(1+\eps)f_\eta}{\sqrt{k-K+D_+}}
 \qquad(k\ge K).
\]
Since $K\le2^{37}c^{-6}\eps^{-14}$, the threshold in~\eqref{eq:modulus} gives $D_-/k\le\eps/4$ and $K/k\le\eps/4$. Multiplication by $\sqrt k$ therefore places the two scalar factors between $1-2\eps$ and $1+2\eps$ in the required directions. The barrier approximation gives a grid error at most $5\eps$. Linear interpolation contributes at most $L_k^{-1/2}\le\eps$, using $|J(x)-J(y)|\le\sqrt{|x-y|}$. This proves~\eqref{eq:modulus}.
\end{proof}

\begin{figure}[tbp]
\centering
\begin{tikzpicture}
\begin{axis}[width=.47\textwidth,height=5.6cm,xmin=0,xmax=1,ymin=0,ymax=.43,
xlabel={$x$},ylabel={normalized height},title={Same group width, different seeds},
tick label style={font=\small},title style={font=\small},legend style={font=\scriptsize,at={(.5,-.27)},anchor=north,draw=none},legend columns=2]
\addplot[black,thick] table[x=x,y=limit]{profile_mountain.dat};\addlegendentry{$J$}
\addplot[blue] table[x=x,y=observed]{profile_mountain.dat};\addlegendentry{$000111$}
\addplot[red,dashed] table[x=x,y=observed]{profile_asymmetric.dat};\addlegendentry{$001011$}
\addplot[teal,densely dotted,thick] table[x=x,y=observed]{profile_touching.dat};\addlegendentry{$010101$}
\end{axis}
\end{tikzpicture}\hfill
\begin{tikzpicture}
\begin{axis}[width=.47\textwidth,height=5.6cm,xmin=0,xmax=1,ymin=-.11,ymax=.19,
xlabel={$x$},title={Non-dyadic widths $3:2:4$},tick label style={font=\small},title style={font=\small},
legend style={font=\scriptsize,at={(.5,-.27)},anchor=north,draw=none},legend columns=2]
\addplot[black,thick] table[x=x,y=limit]{profile_unequal.dat};\addlegendentry{limit}
\addplot[blue,dashed] table[x=x,y=observed]{profile_unequal.dat};\addlegendentry{level 13}
\end{axis}
\end{tikzpicture}
\vspace{12mm}
\caption{Exact word samples at level $k=13$, with linear interpolation, compared with the proved limits. The left seeds all have signature $(3)$, including the initially nonprimitive seed $010101$. The right seed is $0^31^3\overline{0^21^2}0^41^4$, with signature $(3,2,4)$. These finite profiles illustrate different transients; the proof does not use a numerical fit.}\label{fig:ordinaryprofiles}
\end{figure}
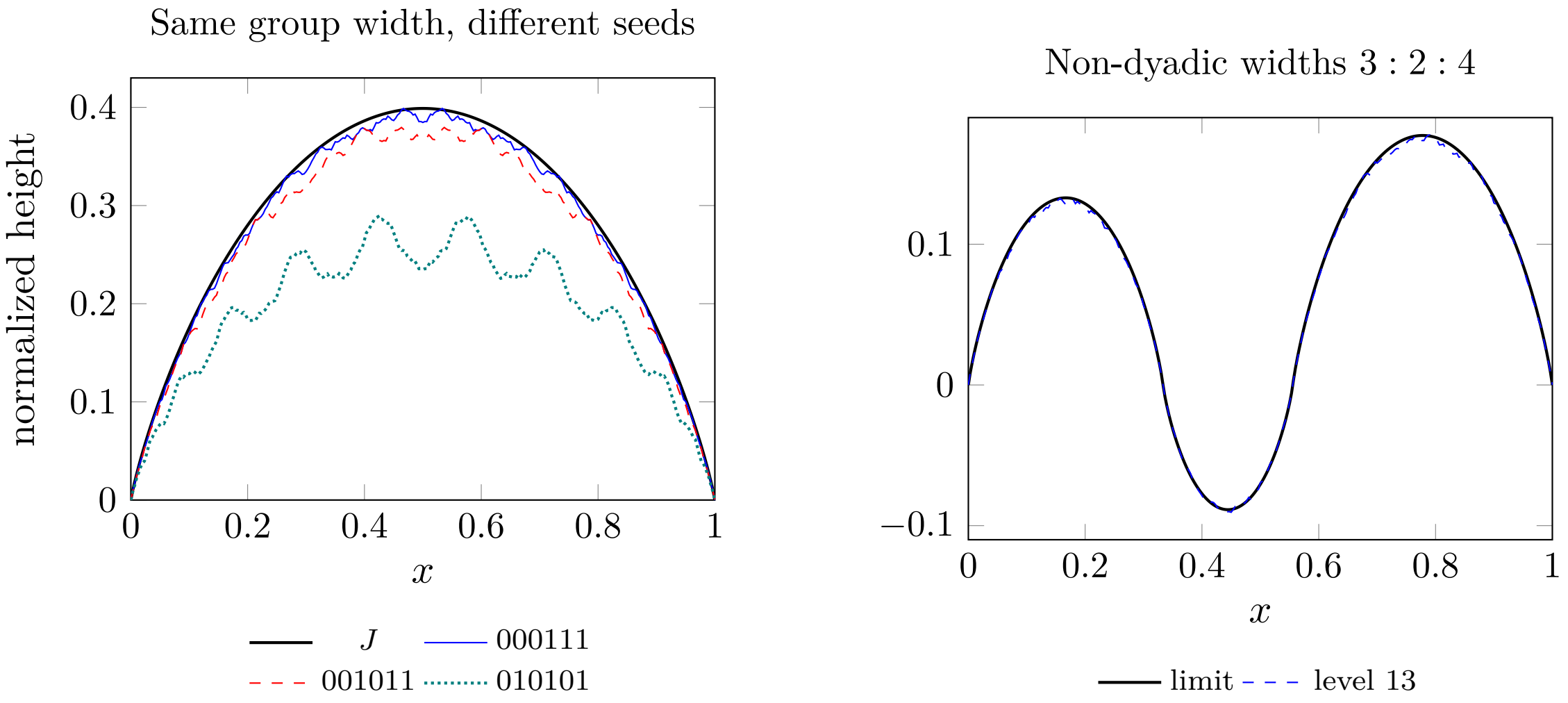

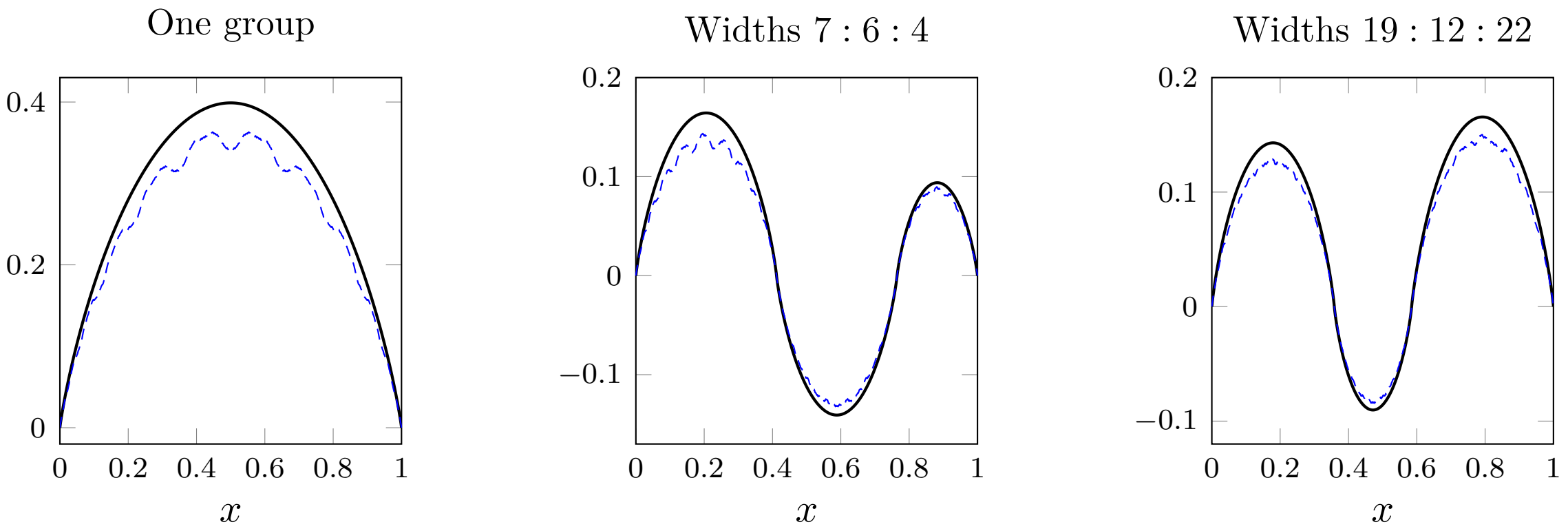
\begin{figure}[htbp]
\centering
\begin{tikzpicture}
\begin{axis}[width=.32\textwidth,height=5.1cm,xmin=0,xmax=1,ymin=-.02,ymax=.43,
title={One group},xlabel={$x$},tick label style={font=\scriptsize},title style={font=\small}]
\addplot[black,thick] table[x=x,y=limit] {modified_profile_one_group.dat};
\addplot[blue,densely dashed] table[x=x,y=observed_sqrt_2j] {modified_profile_one_group.dat};
\end{axis}
\end{tikzpicture}\hfill
\begin{tikzpicture}
\begin{axis}[width=.32\textwidth,height=5.1cm,xmin=0,xmax=1,ymin=-.17,ymax=.20,
title={Widths $7:6:4$},xlabel={$x$},tick label style={font=\scriptsize},title style={font=\small}]
\addplot[black,thick] table[x=x,y=limit] {modified_profile_three_groups.dat};
\addplot[blue,densely dashed] table[x=x,y=observed_sqrt_2j] {modified_profile_three_groups.dat};
\end{axis}
\end{tikzpicture}\hfill
\begin{tikzpicture}
\begin{axis}[width=.32\textwidth,height=5.1cm,xmin=0,xmax=1,ymin=-.12,ymax=.20,
title={Widths $19:12:22$},xlabel={$x$},tick label style={font=\scriptsize},title style={font=\small}]
\addplot[black,thick] table[x=x,y=limit] {modified_profile_unequal_groups.dat};
\addplot[blue,densely dashed] table[x=x,y=observed_sqrt_2j] {modified_profile_unequal_groups.dat};
\end{axis}
\end{tikzpicture}
\caption{Proved limiting profiles (solid black) and finite modified odd-word samples (dashed blue) at the levels in the table. The different vertical scales keep the signed arches visible. The limiting widths belong to the actual positively perturbed recursion.}\label{fig:modifiedprofiles}
\end{figure}

\paragraph{Meaning of the quantitative bound.}
The modulus is an effective theoretical guarantee, not a practical
error estimate at computationally accessible levels. For example,
when $a=1$ and $\eps=0.1$, its sufficient threshold is
\[
 2^{37}(512+16\pi^2)^4\,10^{19}\approx2.8\times10^{41},
\]
and the guaranteed error is $6\eps=0.6$. The parameter $k$ counts
word transformations, so this threshold is already enormous before
converting it to the word length $2^k$. The exponent $1/19$ comes
from the conservative comparison in [D]; no optimality is claimed.
The finite profiles in Figures~\ref{fig:ordinaryprofiles}
and~\ref{fig:modifiedprofiles} suggest much faster convergence,
but establish neither a sharper rate nor a usable uniform error bound.

\begin{corollary}[The complete normalized word profile]\label{cor:profile}
For the signature in~\eqref{eq:groups}, define on $B_i/M\le x\le B_{i+1}/M$
\begin{equation}\label{eq:profile}
 \mathcal H_{\boldsymbol a}(x)=(-1)^i\frac{a_i}{M}
 J\left(\frac{Mx-B_i}{a_i}\right).
\end{equation}
Then
\[
 \norm{\frac{\sqrt k}{M2^k}h_{U_k}(M2^k\,\cdot)
       -\mathcal H_{\boldsymbol a}}=O_{\boldsymbol a}(k^{-1/19}).
\]
Two seeds have the same normalized word profile if and only if their ordered normalized sign-group widths agree. In particular $Q_U(n)=n/2+O_U(n/\sqrt{\log n})$.
\end{corollary}
\begin{proof}
On group $i$, exact transport reduces the normalized height to $(-1)^i a_i/M$ times its local normalized Dyck height. Theorem~\ref{thm:gaussian} proves the uniform assertion. The profile is nonzero between successive group joins and zero precisely at those joins, so it recovers all normalized widths. For the sequence estimate, the core definitions express $F(m)-m/2$ and $G(m)-m/2$ as signed half-heights plus $O(k)$. Equation~\eqref{eq:reconstruction}, with $m\asymp M2^k$, gives the result.
\end{proof}

\FloatBarrier
\Needspace{13\baselineskip}
\subsection{Exact recovery and macroscopic stability}
\begin{proposition}[Injectivity and finite recognition]\label{prop:recognition}
Both maps $T_b$ are injective on their domains. For fixed $M$, the prescribed prefix through $H_M$ determines its seed by
\begin{equation}\label{eq:recovery}
 U_1[j]=\frac{Q_U(12M+6j-1)-Q_U(12M+6j-7)}6,
 \qquad 0\le j<2M.
\end{equation}
There are exactly $\binom{2M-2}{M-1}$ distinct canonical prefixes of mass $M$. Membership in this finite class can be decided by recovering candidate bits, checking balance and endpoint symbols, and comparing the reconstructed prefix.
\end{proposition}
\begin{proof}
Given an output word and its initial state, assign each emitted bit to the tape selected by the preceding state. This uniquely reconstructs both consumed tapes. In the image of $T_1$ they are both $P$; in the image of $T_0$ they are $P1$ and $P^-$. Thus $P$ is recovered uniquely. Formula~\eqref{eq:recovery} follows from $F(t)=(Q_U(6t-7)+1)/6$ for $t\ge2$ and the increments of $F$ on its first, odd block. All accessed indices are within the prescribed prefix. Counting the $M-1$ internal ones among $2M-2$ available positions proves the count and injectivity of prefixes. Equality of a candidate prefix with its word reconstruction invokes Theorem~\ref{thm:existence}, so the recognition test certifies the infinite continuation, rather than merely a finite fit.
\end{proof}

\begin{corollary}[Macroscopic stability within a fixed signature]\label{cor:stability}
Let $U,V$ have the same mass $M$ and the same sign-group signature. Then
\[
 Q_U(n)-Q_V(n)=O_{U,V}\left(\frac{n}{(\log n)^{1/2+1/19}}\right).
\]
If $U\ne V$, their word iterates nevertheless differ at every level.
\end{corollary}
\begin{proof}
Their core clocks agree exactly. Subtracting the core formulas cancels all boundary and clock terms; the remaining differences are half-height differences at the same grid positions. Corollary~\ref{cor:profile} bounds them by $O(L_k k^{-1/2-1/19})$. Reconstruction gives the displayed bound, uniformly including joins. Injectivity prevents equality of any pair of corresponding word iterates.
\end{proof}

Thus the ordered widths are exact surviving macroscopic data, while the internal seed shapes become lower-order data. This is a proved stability statement inside the encoded family; the next section treats a different, exact notion of stability for ordinary prescribed sequence values.

\section{Finite certificates for equality of the entire generated tail}\label{sec:tail}
Fix a canonical word sequence $Q=Q_U$, set $H=H_M$, and write
\[
 A(n)=n-Q(n-3),\qquad B(n)=n-Q(n-6)\quad(n>H).
\]
The six-step law implies
\begin{equation}\label{eq:monotoneparents}
 A(n+6)-A(n),\ B(n+6)-B(n)\in\{0,6\}.
\end{equation}
Both parents tend to infinity without using the Gaussian theorem.
Indeed, at $n=6s_k+r$ each relevant core is evaluated at $s_k+O(1)$,
and hence equals $A_k+O(1)$ by the increment bound. Both parents are
therefore $6(s_k-A_k)+O(1)=3L_k-6\delta_k+O(1)\to\infty$
along this subsequence on each ray. Monotonicity gives divergence
on the whole ray. Their residues are constant on each of the six rays.

\begin{theorem}[Finite graph criterion]\label{thm:graph}
Let $q(1),\ldots,q(H)$ be a positive prefix satisfying
\[
 q(j)=Q(j)\qquad(H-5\le j\le H).
\]
Set $d_j=q(j)-Q(j)$ for $1\le j\le H$, and $d_0=0$. There is an effectively computable finite graph on $\{0,1,\ldots,H\}$ with the following property: the new prefix generates exactly $Q(n)$ for every $n>H$ if and only if
\begin{equation}\label{eq:graphconstraint}
 d_i+d_j=0
\end{equation}
for every edge $\{i,j\}$, with loops allowed.

The graph is constructed by inspecting successive $n>H$ and adding the edge between $A(n)$ and $B(n)$, replacing each endpoint greater than $H$ by zero. Edges $\{0,0\}$ may be omitted. Stop once both parents exceed $H$ on each of the six index rays. This stopping rule is finite and certifies all future constraints.
\end{theorem}
\begin{proof}
Equation~\eqref{eq:monotoneparents} proves that, once both parents exceed $H$ on a ray, they do so forever on that ray. Parent divergence proves termination. Thus the construction includes every nontrivial constraint for the infinite tail.

Suppose first the graph constraints hold. Induct on $n>H$. The lagged values $q(n-3),q(n-6)$ either belong to the unchanged final six prefix entries or to the already identical generated tail. Hence the new recursive parents are exactly $A(n),B(n)$ and are positive and backward. The difference between the two recurrence values is $d_{A(n)}+d_{B(n)}$, interpreting differences beyond $H$ as zero. It vanishes by construction. The new value is therefore the positive number $Q(n)$, completing the induction. Conversely, if the entire generated tail agrees, the same lag argument fixes every parent and subtracting the recurrences gives every graph constraint.
\end{proof}

\begin{corollary}[Complete integer parametrization]\label{cor:graphspace}
Pin vertices $0,H-5,\ldots,H$ to zero. A connected graph component meeting a pinned vertex or containing an odd cycle forces all its differences to be zero. Every other component is bipartite and contributes one free integer parameter: assign opposite signs of that parameter to its two color classes. Retain precisely the parameters for which all prescribed values remain positive.
\end{corollary}
\begin{proof}
Each edge reverses the sign of the difference. A pinned value propagates zero; an odd cycle gives $d=-d$, hence $d=0$ over the integers. A bipartite unpinned component has exactly one free signed value. These describe all solutions of~\eqref{eq:graphconstraint}.
\end{proof}

\subsection{An explicit family of independent invisible changes}
The first parent values on the six rays determine precisely which prefix coordinates are never read as outer parents. Let $e=U_2[1]$ and $z=U_2[2]$. Define
\begin{equation}\label{eq:thresholds}
\begin{array}{c|c}
r&\beta_r\\\hline
0&12M\\
1&12M+7-6e\\
2&12M-4+6e\\
3&12M-3\\
4&12M+10-6(e+z)\\
5&12M-7+6(e+z)
\end{array}
\end{equation}

\begin{theorem}[Exactly $12M-3$ never-read coordinates]\label{thm:unread}
The union of all outer-parent indices after $H$ is
\[
 \bigcup_{r=0}^5\{j\ge\beta_r:j\equiv r\pmod6\}.
\]
Consequently
\[
 E_U=\{j\ge1:j<\beta_{j\bmod6}\}
\]
has exactly $12M-3$ elements, all at most $H-6$. Its coordinates can be changed independently to arbitrary positive integers in the prescribed prefix without changing any generated value after $H$. Restricting the new values to positive odd integers preserves oddness of the whole sequence.
\end{theorem}
\begin{proof}
Each of the twelve parent rays is nondecreasing with increments zero or six and tends to infinity, so it visits every member of its residue class from its initial value onward. For $m_0=4M+1$, the initial core values needed for $n=6m_0+r$, $0\le r<6$, are
\begin{align*}
F(m_0)&=2M+1,&G(m_0-1)&=2M,\\
G(m_0)&=2M+e,&F(m_0+1)&=2M+2-e,\\
G(m_0+1)&=2M+e+z,&F(m_0+2)&=2M+3-e-z.
\end{align*}
They follow directly from the first three symbols $0,e,z$ of the even block $U_2$. Substitution in the parent formulas from~\eqref{eq:reconstruction}, followed by taking the minimum among rays with the same residue, gives~\eqref{eq:thresholds}. Each residue occurs. This proves the exact union assertion.

Now $\sum_{r=0}^5\beta_r=72M+3$. For residue zero the number of positive integers below $\beta_0$ is $\beta_0/6-1$; for $1\le r\le5$ it is $(\beta_r-r)/6$. Summing gives $12M-3$. Moreover $\beta_r\le12M+10\le24M$, so every never-read coordinate is at most $24M-1=H-6$. Such coordinates are never used as the delayed inner values either, since $n-6\ge H-5$ after the prescribed prefix. They are unpinned isolated vertices in Theorem~\ref{thm:graph}, proving the claimed freedom.
\end{proof}

This exact freedom depends on the chosen recurrence start $H+1$. It does not imply nonuniqueness for a shorter prescribed initial-value problem. Values that have been prescribed through $H$ are not required to satisfy the recurrence earlier.

\section{Modified word dynamics}\label{sec:modified}
The positive edit is governed by two boundary modifications of the ordinary word maps. We first establish their closure and width law. If $P$ is balanced, begins $01$, and ends in $1$, write $\sigma P=10P[2:]$, where $P[2:]$ deletes the first two symbols. Define
\begin{equation}\label{eq:modifiedmaps}
 W=S_0(P)=I_0\bigl((\sigma P)01,P^-\bigr),\qquad
 S(P)=S_1(W)=I_1\bigl(1W[2:]1,W[1:]1\bigr).
\end{equation}
Concatenation is intended in these expressions.

\begin{theorem}[Closure and exact widths for the modified map]\label{thm:modified}
Both machines in~\eqref{eq:modifiedmaps} are strict and terminate. If $|P|=L$, then $W$ has length $2L+1$, begins $100$, ends in $1$, and has one more zero than one. The word $S(P)$ is balanced, begins $01$, ends in $1$, and has length $4L+2$. Thus $S$ can be iterated indefinitely.

If $P$ has signature $(a_0,\ldots,a_{R-1})$, the number $R$ of sign groups is preserved. For $R=1$ the new signature is $(4a_0+1)$. For $R\ge3$ it is
\begin{equation}\label{eq:affinewidths}
 (4a_0-1,\ 4a_1,\ldots,4a_{R-2},\ 4a_{R-1}+2).
\end{equation}
\end{theorem}
\begin{proof}
Compare the first machine with $T_0(P)=I_0(P1,P^-)$. The ordinary output starts $010$; replacing the first two symbols of its zero tape by $10$ changes precisely those first three outputs to $100$. After these outputs both machines have read two symbols from the zero tape and one from the one tape and are in state zero. They synchronize until the ordinary zero tape reaches its final appended $1$. Replacing that last tape symbol by $01$ emits an extra $0$, keeps state zero, then emits $1$ and resumes the ordinary state and tape positions. Strict termination follows from that of $T_0$.

After the appended final zero-tape symbol of $T_0$ is emitted, all remaining symbols from the other tape must be $1$; a zero would request the exhausted tape. The insertion therefore takes place in the final positive descent of $T_0(P)$. The stated length, endpoints and excess-zero count for $W$ follow.

Put $Z=W[2:]1$. It is balanced, starts in zero and ends in one. In the second machine the first two outputs are $01$, after which both remaining tapes are $Z$ and the state is one. Consequently $S(P)=01\,T_1(Z)$. This proves strictness and closure.

For widths, form $Z$ from $T_0(P)$ by removing its initial excursion $01$, inserting one zero in its final positive descent, and appending one final one. Signed transport first doubles every original group width. Removing the first excursion subtracts one from the first semilength; that group remains nonempty since its doubled semilength is at least two. The final insertion and appended one add one to the last semilength, without changing any intervening sign. For $R\ge3$, $Z$ therefore has signature
\[
 (2a_0-1,\ 2a_1,\ldots,2a_{R-2},\ 2a_{R-1}+1).
\]
For $R=1$ the two adjustments cancel. Applying $T_1$ doubles these widths and prepending $01$ adds one to the first positive group, giving the formulas claimed.
\end{proof}

\begin{corollary}[Limiting group proportions]\label{cor:modifiedwidths}
For $R\ge3$, normalized sign-group widths in $S^j(P)$ tend to the proportions
\begin{equation}\label{eq:shiftedweights}
 (3a_0-1,\ 3a_1,\ldots,3a_{R-2},\ 3a_{R-1}+2),
\end{equation}
whose sum is $3M+1$, where $M=|P|/2$. Uniform convergence of the corresponding heights is proved in Section~\ref{sec:positivegaussian}.
\end{corollary}
\begin{proof}
The first semilength is $a_0^{(j)}=4^j(a_0-1/3)+1/3$; the last is $a_{R-1}^{(j)}=4^j(a_{R-1}+2/3)-2/3$. Interior semilengths are $4^j a_i$, and their total is $4^j(M+1/3)-1/3$. Divide by this total and let $j$ tend to infinity.
\end{proof}

\section{Global continuation after one positive change}\label{sec:positiveproof}
Two auxiliary cores accommodate the boundary changes. Their six residue equations reduce to strict-machine identities. The initial bridge is the point at which the single prescribed change enters this infinite construction.

\begin{theorem}[Global continuation after one positive edit]\label{thm:positivefamily}
Let $U$ be any balanced word of length $2M$ beginning in $0$ and ending in $01$. Prescribe $Q_U(1),\ldots,Q_U(H_M)$, with just the change
\[
 q(24M-9)=Q_U(24M-9)+6,\qquad H_M=24M+5.
\]
Starting the delayed recurrence at $H_M+1$ gives a global positive odd solution. It satisfies
\[
 1\le q(n)\le n\quad(n\ge1),\qquad
 q(n+6)-q(n)\in\{0,6\}\quad(n\ge2).
\]
Every positive odd value is attained, each with finite multiplicity. Its exact cores follow the modified word dynamics~\eqref{eq:modifiedmaps}, with the sparse defects~\eqref{eq:fourcores} and clock~\eqref{eq:newclock}. 
\end{theorem}

\subsection{Construction and the initial bridge}
Write $R=T_0(U)$. Since $U$ ends in $01$, the last symbol of the one tape $U^-$ is $0$. Immediately after reading it, the state is zero and the head identity gives $o=j=2M-1$. The consumed one tape contributes $M-1$ ones, so the consumed zero-tape prefix has $M$ ones. In $U1$ this occurs only at prefix length $2M$, since $U$ ends in one. Its only unread symbol is therefore the appended $1$. The preceding output must be $1$ to select the one tape, proving that $R$ ends in $101$. Set
\begin{equation}\label{eq:initialbridge}
 E=R[0:|R|-3],\qquad W_{-1}=10E,\qquad
 P_0=01\,T_1(E1)=01\,T_1\bigl(R[0:|R|-2]\bigr).
\end{equation}
The word $E1$ is balanced, begins in $0$ and ends in $1$: it is $R$ with its final excursion $01$ removed. Hence $P_0$ is admissible and begins $010$. The virtual even word $W_{-1}$ begins $100$, has length $4M-1$, and has one more zero than one; it need not end in $1$. Directly from the tapes,
\[
 P_0=I_1(1E1,0E1)=S_1(W_{-1}).
\]

For $j\ge0$ put $W_j=S_0(P_j)$ and $P_{j+1}=S_1(W_j)$. Define
\begin{equation}\label{eq:newclock}
\begin{gathered}
 L_0=8M-2,\quad s_0=8M-3,\quad e_{-1}=4M-2,\\
 |P_j|=L_j,\quad e_j=s_j+L_j,\quad |W_j|=2L_j+1,\\
 s_{j+1}=e_j+2L_j+1,\qquad L_{j+1}=4L_j+2.
\end{gathered}
\end{equation}
In particular $s_j=L_j-j-1$. Take the original cores $F_U,G_U$ for $m<s_0$. On the later blocks, define
\begin{align}
 F(s_j+t)&=L_j/2+o_{P_j}(t),&
 G(s_j+t)&=L_j/2+z_{P_j}(t)
 &&(0\le t\le L_j),\label{eq:newodd}\\
 F(e_j+t)&=L_j+z_{W_j}(t),&
 G(e_j+t)&=L_j+o_{W_j}(t+1)-\1_{\{0\}}(t)
 &&(0\le t\le2L_j).\label{eq:neweven}
\end{align}
Shared endpoints agree, and the next odd block supplies the value at $e_j+2L_j+1$. Introduce
\begin{equation}\label{eq:fourcores}
 X(m)=F(m)+\1_{\{e_{-1},e_0,e_1,\ldots\}}(m-1),\qquad
 Y(m)=G(m)-\1_{\{s_0,s_1,\ldots\}}(m-1).
\end{equation}
Thus the positive correction occurs immediately after an even start and the negative correction immediately after an odd start.

The construction agrees with $F_U,G_U$ through $s_0$, including the common value $F(s_0)=G(s_0)=4M-1$. On $[e_{-1},s_0]$ it can also be written as one even block with word $W_{-1}$, base value $2M-1$, and the same exceptional subtraction at its first position as in~\eqref{eq:neweven}. Indeed its first two symbols $10$ describe the last $01$ of $U$ in the cores, and its remaining symbols are the prefix $E$ of $R$. This observation supplies an actual parent block for the first application of $S_1$.

Reconstruct $q(1)=1$ and all later values by
\begin{equation}\label{eq:newreconstruction}
\begin{array}{c|c|c}
r&q(6m+r)&\text{range}\\\hline
0&6G(m)+1&m\ge1\\
1&6F(m+2)-1&m\ge1\\
2&6G(m+1)+1&m\ge0\\
3&6X(m+1)+3&m\ge0\\
4&6Y(m+2)-3&m\ge0\\
5&6F(m+2)-1&m\ge0.
\end{array}
\end{equation}

\begin{lemma}[Bounds, joins and the prescribed prefix]\label{lem:positivebounds}
All four cores are nondecreasing, unbounded, and have increments in $\{0,1\}$. They have value zero at $m=1$ and value one at $m=2$; also $F(3)=1$. Construction~\eqref{eq:newreconstruction} has exactly the prescribed prefix in Theorem~\ref{thm:positivefamily} and satisfies its positivity, upper bound and six-step law.
\end{lemma}
\begin{proof}
For $F,G$, the assertion follows from the prefix counts, including the exceptional first even value. At an even start the first three symbols $100$ give
\[
 F(e),F(e+1),F(e+2)=L,L,L+1,
 \qquad G(e),G(e+1),G(e+2)=L,L+1,L+1.
\]
At an odd start, the prefix $01$ gives $G(s),G(s+1),G(s+2)=L/2,L/2+1,L/2+1$. Raising the middle value in the former $F$ triple defines $X$; lowering the middle value in the latter $G$ triple defines $Y$. Both preserve zero-or-one increments. At $e_{-1}$, the final $01$ of $U$ gives the same required $F$ triple. At every other boundary the terminal counts and the next initial counts agree. The block amplitudes tend to infinity.

The initial core values imply $1\le F(m),G(m),X(m),Y(m)\le m-1$ for $m\ge2$, and $F(m)\le m-2$ for $m\ge3$. Substitution in the six rows proves $1\le q(n)\le n$ and the six-step law; the few rows using core index one give $q(2)=1$ and $q(3)=3$ directly.

For $M\ge2$, the prescribed prefix uses core indices at most $4M+2\le s_0$. There $F,G$ equal the original cores, $Y=G$, and the only change is $X(4M-1)=F_U(4M-1)+1$. It occurs only at sequence index $24M-9$. For $M=1$, the four cores at indices $1,\ldots,6$ are
\[
\begin{array}{c|rrrrrr}
F&0&1&1&2&3&3\\
G&0&1&2&2&3&4\\
X&0&1&2&2&3&3\\
Y&0&1&2&2&3&3.
\end{array}
\]
The reconstruction through $H_1=29$ again changes only $q(15)$ by $6$; the extra $G(6)$ is not used there, while $Y(6)$ has its original value.
\end{proof}

\subsection{The six equations to be verified}
Direct substitution in the recurrence reduces its six rows to the following identities, for a core index $m>4M$:
\begin{align}
G(m)&=X(m-X(m))+F(m+1-G(m-1)),\tag{C0}\label{eq:C0}\\
F(m)&=Y(m-Y(m-1))+G(m-F(m-1)-1),\tag{C1}\label{eq:C1}\\
G(m)&=X(m-F(m))+F(m+1-G(m-1)),\tag{C2}\label{eq:C2}\\
X(m)&=G(m-G(m-1))+G(m-X(m-1)-1),\tag{C3}\label{eq:C3}\\
Y(m)&=F(m-F(m))+F(m+1-Y(m-1)),\tag{C4}\label{eq:C4}\\
F(m)&=Y(m-G(m-1))+G(m-F(m-1)-1).\tag{C5}\label{eq:C5}
\end{align}
For sequence index $n=6k+r$, rows $r=0,1,2,3,4,5$ use respectively (C0) at $k$, (C1) at $k+2$, (C2) at $k+1$, (C3) at $k+1$, (C4) at $k+2$, and (C5) at $k+2$. The bounds in Lemma~\ref{lem:positivebounds}, together with $G(4M)=Y(4M)=2M\ge2$, put every displayed argument in $[1,m-1]$.

\begin{lemma}[Two machine count identities]\label{lem:machinecounts}
Let a strict machine $I_b$ have tape prefix-one counts $x,y$ and output counts $o,z$. For every emission $t$ in range,
\begin{align*}
o(t)&=x(z(t-1)+1-b)+y(o(t-1)+b),\\
o(t-1)&=x(z(t)-b)+y(o(t-1)+b).
\end{align*}
For the second identity when $b=1$, assume that the first output is zero.
\end{lemma}
\begin{proof}
After any output with last bit $c$, the consumed tape lengths are $i=z+c-b$ and $j=o+b-c$. Conditioning on the preceding state and counting the next emitted one gives the first identity. For the second, condition on the current emitted bit. If it is zero, the head positions give the identity directly. If it is one, the last symbol read from the zero tape is one; subtracting that symbol decreases its prefix count by one. The stated initial condition for $b=1$ ensures that this last zero-tape symbol exists. This proves the second identity, including the first emission.
\end{proof}

\subsection{Even child blocks, including their terminal boundary}
Let $P$ be a parent odd word of length $L=2A$, with parent start $s$, child start $e=s+L$, and $W=S_0(P)$. Write $p=o_P$ and extend it by
\[
 p(L+1)=A,\qquad p(L+2)=A+1.
\]
These are actual nearby core values: $F(s+L+1)=L$ and $F(s+L+2)=L+1$, from the child's initial $100$. Extend the child word by a final one, using $W1$ when a count at $|W|+1$ is needed. This is the strict output obtained by appending the deleted final one to the one tape.

The zero-tape counts for $(\sigma P)01$ are $x(v)=p(v)+\1_{\{1\}}(v)$, and the extended one-tape counts are $y(v)=p(v)$. Lemma~\ref{lem:machinecounts} gives
\begin{equation}\label{eq:evencountproof}
\begin{split}
 o(t-1)&=p(z(t))+\1_{\{1\}}(z(t))+p(o(t-1)),\\
 o(t+1)&=p(z(t)+1)+\1_{\{0\}}(z(t))+p(o(t)).
\end{split}
\end{equation}
These identities cover $1\le t\le2L+1$, including the shared next odd start. For the second identity at $t=2L+1$, the appended final one is essential.

Set $m=e+t$, $u=o(t-1)$, $z=z(t)$, $\eta=\1_{\{1\}}(t)$ and $\xi=\1_{\{2\}}(t)$. The exact argument substitutions in (C0)--(C5) are
\[
\begin{array}{c|c}
\text{argument}&\text{parent position}\\\hline
m-G(m-1)=m-Y(m-1)&s+z+\eta\\
m-F(m-1)-1&s+u\\
m-X(m-1)-1&s+u-\xi\\
m-F(m)&s+o(t)\\
m-X(m)&s+o(t)-\eta\\
m+1-G(m-1)=m+1-Y(m-1)&s+z+1+\eta.
\end{array}
\]
Within the parent block, $X=F$, $Y=G-\1_{\{s+1\}}$, $F(s+v)=A+p(v)$ and $G(s+v)=A+v-p(v)$. The latter formulas use the just-stated endpoint extensions where needed.

For $t\ge2$, the first count identity gives (C5) directly; at $t=1$ its right side is $L+1-p(1)-1=L=F(e+1)$. Equation (C1) is identical to (C5), since $Y(m-1)=G(m-1)$. The second count identity gives (C2) for $t\ge2$; at $t=1$, $p(2)=1$ supplies its right side $L+1=G(e+1)$.

The remaining differences are precisely the seam terms. Since $W$ begins $100$, $z(t)=0$ only at $t=1$, and $z(t)=1$ only at $t=2$. Replacing the right side of (C5) by that of (C3) adds $\eta+\xi$ at the first argument and subtracts $\xi$ at the second: at $t=2$, $u=1$ and $G(s+1)-G(s)=1$. The net change is $\eta=X(m)-F(m)$. Equations (C0) and (C2) differ only when $t=1$, where $X(s)=X(s+1)$ because $P$ begins in zero. Finally, (C4) equals (C2), since the relevant parent $X$ values equal $F$ and the child has $Y=G$. Thus all six equations hold through the next odd start.

\subsection{Odd child blocks, including their terminal boundary}
This argument also covers the first bridge word. Let an even parent word $W$ have length $h=2A+1$, start $e$, one more zero than one, and prefix $100$. It need not end in one. Put $p=o_W$ and $p(h+1)=p(h)+1=A+1$. Its odd child is
\[
 P=S_1(W)=01\,T_1(W[2:]1),\qquad |P|=2h,\quad s=e+h.
\]
It begins $010$. The parent formulas, including the values supplied at the new boundary, are
\[
\begin{gathered}
 F(e+v)=A+v-p(v),\qquad
 G(e+v)=A+p(v+1)-\1_{\{0\}}(v),\\
 X(e+v)=F(e+v)+\1_{\{1\}}(v),\qquad Y(e+v)=G(e+v).
\end{gathered}
\]
Here $F$ may be evaluated through $v=h+1$, $G$ and $Y$ through $v=h$, and $X$ through $v=h$. The extensions agree with $F(s)=G(s)=h$ and $F(s+1)=h$.

The two tape counts of $S_1$ are
\[
 x(v)=p(v+1)-\1_{\{0\}}(v),\qquad y(v)=p(v+1)-1.
\]
For child counts $o,z$, put $u=o(t-1)$, $v=z(t-1)$ and $z_t=z(t)$. Lemma~\ref{lem:machinecounts} gives
\begin{equation}\label{eq:oddcountproof}
\begin{split}
o(t)&=p(v+1)+p(u+2)-1-\1_{\{0\}}(v),\\
u&=p(z_t)+p(u+2)-1-\1_{\{1\}}(z_t).
\end{split}
\end{equation}
These cover $1\le t\le2h$. In this range $\1_{\{0\}}(v)=\eta$ and $\1_{\{1\}}(z_t)=\eta+\xi$, where $\eta=\1_{\{1\}}(t)$ and $\xi=\1_{\{2\}}(t)$.

At $m=s+t$, the argument table is
\[
\begin{array}{c|c}
\text{argument}&\text{parent position}\\\hline
m-G(m-1)&e+u+1\\
m-Y(m-1)&e+u+1+\xi\\
m-F(m-1)-1=m-X(m-1)-1&e+v\\
m-F(m)=m-X(m)&e+z_t\\
m+1-G(m-1)&e+u+2\\
m+1-Y(m-1)&e+u+2+\xi.
\end{array}
\]
The first identity in~\eqref{eq:oddcountproof} gives (C5) and (C3). The extra shift in (C1) occurs only at $t=2$, where $u=0$ and $G(e+1)=G(e+2)$, so (C1) follows too. The second count identity gives (C2), and (C0) is identical because the odd child has $X=F$.

To pass from (C2) to (C4), replacing the parent $X$ by $F$ subtracts $\eta+\xi$. The extra shift in its second argument adds $\xi$, since $F(e+3)-F(e+2)=1$ from the parent's prefix $100$. The net subtraction is $\eta$, exactly the child difference $G(m)-Y(m)$. This proves (C4). The endpoint $t=2h$ uses $p(h+1)=A+1$ and the initial zero of the child, not a recursively assumed extension. All six equations therefore hold through the next even start.

\subsection{Completion of the recurrence proof}
\begin{proof}[Proof of Theorem~\ref{thm:positivefamily}]
The bridge \eqref{eq:initialbridge} and Theorem~\ref{thm:modified}
define infinitely many blocks. The preceding calculations prove
(C0)--(C5) for every $m>s_0$: the first odd block uses the virtual
parent $W_{-1}$, and each later block uses its actual predecessor.
The terminal boundary of each block is included, so every seam is covered.

It remains to check $4M<m\le s_0$. Throughout this interval the current and preceding four cores equal $F_U,G_U$ in their respective roles. No parent $Y$ correction can occur because its first location is $s_0+1$. The only possible parent $X$ correction before $s_0$ is at $4M-1$. But $m-F_U(m)$ is nondecreasing and
\[
 s_0-F_U(s_0)=(8M-3)-(4M-1)=4M-2,
\]
so both parent $X$ arguments avoid that correction. Hence (C0)--(C5) reduce to the original proved core identities~\eqref{eq:Frec}--\eqref{eq:Grec}. This includes $m=s_0$.

Now apply the six-row reduction to every $n>H_M$. By Lemma~\ref{lem:positivebounds}, the delayed parents are positive and strictly backward: $n-q(n-3)\ge3$, $n-q(n-6)\ge6$, and both are less than $n$. All required values are therefore in the stated domain. The six identities prove the delayed recurrence, and strict backward evaluation gives uniqueness from the prescribed prefix. Positivity and the six-step law were proved before using the recurrence. The unbounded unit-step cores in rows $0,3,5$, together with the small initial values, give every positive odd value with finite multiplicity.

\end{proof}

\subsection{New exact width laws and permanent separation}
\begin{corollary}[Widths after a single initial-value change]\label{cor:positivewidths}
Let the original word $U$ have sign-group signature $(c_0,\ldots,c_{R-1})$. The modified odd blocks have exactly $R$ sign groups. If $R\ge3$, their first signature is
\[
 (4c_0+1,\ 4c_1,\ldots,4c_{R-2},\ 4c_{R-1}-2),
\]
and their normalized widths tend to the ratio
\begin{equation}\label{eq:actualnewwidths}
 (6c_0+1):(6c_1):\cdots:(6c_{R-2}):(6c_{R-1}-2),
\end{equation}
with total weight $6M-1$. If $R=1$, every modified odd block has one positive sign group.
\end{corollary}
\begin{proof}
The last $01$ of $T_0(U)$ is a positive excursion in the last group. Removing it subtracts one from that group's semilength after the original doubling. Applying $T_1$ doubles the remaining semilengths, and prepending $01$ adds one to the first group. This gives the first signature; when $R=1$ it is $(4M-1)$. Apply Theorem~\ref{thm:modified} and Corollary~\ref{cor:modifiedwidths} to the subsequent $S$ iterates and divide the resulting integer proportions by two to obtain~\eqref{eq:actualnewwidths}.
\end{proof}

In particular, changing only $q(63)$ by $+6$ in the prescribed $011001$ prefix produces a global solution whose modified odd blocks have limiting sign-group widths $7:6:4$, replacing the original equal ratio. The global one-group case obtained from $01$ by changing $q(15)$ by $+6$ is included in the same construction. These assertions concern maximal sign groups, not eventual primitivity: $P_j$ always begins $01$ and retains that small initial excursion. Gaussian convergence is proved separately in Section~\ref{sec:positivegaussian}.

\begin{corollary}[No eventual canonical recapture]\label{cor:norecapture}
No solution in Theorem~\ref{thm:positivefamily} eventually equals
$Q_V(n+c)$ for any admissible canonical seed $V$ and any integer $c$.
\end{corollary}
\begin{proof}
Suppose such equality holds and put $N=n+c$. The canonical parents
$A=N-Q_V(N-3)$ and $B=N-Q_V(N-6)$ tend to infinity by
Corollary~\ref{cor:profile}. For all sufficiently large $n$, the
recurrence for $q$ therefore reads
\[
 Q_V(N)=Q_V(A)+Q_V(B)-(-1)^n.
\]
The canonical recurrence at $N$ has the same two summands and
forcing $-(-1)^N$. Subtraction forces $c$ to be even.
The residue vector of both canonical and modified solutions is
$(1,5,1,3,3,5)$. Its three even cyclic shifts are distinct, so
$c\equiv0\pmod6$. Write $c=6d$. Every canonical solution then satisfies
\[
 Q_V(6(m+d)+3)-Q_V(6(m+d)-1)=4
\]
for all sufficiently large $m$. The new solution instead has
\[
 q(6e_j+3)-q(6e_j-1)=10
\]
at every even-block start $e_j$, $j\ge0$, because
$X(e_j+1)=F(e_j+1)+1$. Since $e_j\to\infty$, this contradicts
eventual equality.
\end{proof}

\section{Gaussian convergence for the positive-edit family}\label{sec:positivegaussian}
The Gaussian limit extends to the new family. The endpoint edits cannot simply be discarded inside the old comparison proof: an additive error can defeat a lower barrier arbitrarily close to its zero. We retain the sign of the height correction, establish a lower bound on each fixed interior interval, and allow small accumulated buffers in the two comparison functions. Their total size can be made arbitrarily small by starting the comparison sufficiently late.

\subsection{The three boundary maps}
For a nonempty Dyck word $P$, write $R=T_0(P)$. The output corresponding to the final appended one of its zero tape lies in the final descending run of $R$. Let $E(R)$ insert a zero immediately before that marked output and append a final one. Equivalently,
\[
 E(T_0(P))=I_0(P01,P^-)1.
\]
Indeed, after the marked one is emitted the zero tape is exhausted. Strictness of the ordinary machine forces all remaining outputs to be ones. Inserting a zero immediately before that emission keeps the state zero for one extra step, and the rest of the old output then follows unchanged. Appending the final one restores balance; all intermediate heights are nonnegative. Thus this is a Dyck word of length $2|P|+2$. Define
\begin{align}
 \mathcal A(P)&=01\,T_1(T_0(P)[2:]),\label{eq:boundaryA}\\
 \mathcal B(P)&=T_1(E(T_0(P))),\label{eq:boundaryB}\\
 \mathcal S(P)&=01\,T_1(E(T_0(P))[2:]).\label{eq:boundaryS}
\end{align}
For $\mathcal A$ and $\mathcal S$ require $P$ to begin $01$; the removed prefix is then the initial excursion $01$ of $T_0(P)$. The last map is the $S$ defined in \eqref{eq:modifiedmaps}.

Signed transport gives an exact separation of the modified odd word into its maximal sign groups. With at least three groups, the first positive group follows $\mathcal A$, the last follows $\mathcal B$, an interior positive group follows $T_1T_0$, and the complement of an interior negative group follows $T_0T_1$. With only one group the map is $\mathcal S$. The deletion is confined to the first group and the insertion to the final positive descent. Thus the two interior phases are already covered by Theorem~\ref{thm:gaussian}; the boundary maps are the new issue.

\begin{theorem}[Gaussian universality for the boundary maps]\label{thm:boundarygaussian}
Start any of $\mathcal A,\mathcal B,\mathcal S$ from a nonempty Dyck word in its stated domain. Include its balanced intermediate word between the $T_0$ and $T_1$ steps, and call the resulting half-step sequence $V_k$, with $V_0$ the initial word. Then
\[
 \left\|\frac{\sqrt{k}}{|V_k|}h_{V_k}(|V_k|\,\cdot)-J\right\|_\infty
 \longrightarrow0.
\]
The convergence is uniform on $[0,1]$. This theorem asserts no explicit convergence exponent.
\end{theorem}

We prove this by a comparison argument that accommodates all three maps.

\subsection{Bulk positivity and the correct length clock}
Two elementary zero-set observations will be useful. An internal zero of $T_0(P)$ can occur only at output position $2s+2$ where $P$ has the unit excursion $01$ starting at a zero at position $s$. Indeed the last bit at an internal zero is one, so the tape heads are $i=s+2,j=s$ and both parent heights are zero. The external-parent case gives only the terminal zero. Conversely, an initial $01$ produces the zero at output position two. At a zero of $T_1(P)$ both heads coincide at a parent zero. If there is further output, its next two symbols are $00$. Therefore $T_1(P)$ has no unit excursions and preserves primitivity.

After one $\mathcal A$ or $\mathcal S$ step the only unit excursion is the initial $01$. At the next $T_0$ step the only internal zero is consequently at position two; removing that excursion leaves a primitive path. The operation $E$ preserves primitivity, as does $T_1$. Thus after two full steps an $\mathcal A$ or $\mathcal S$ word is $01$ followed by a primitive word, and its subsequent balanced intermediate words are primitive. Similarly, after two $\mathcal B$ steps both full and intermediate words are primitive. In every case, all sufficiently late internal grid heights are positive except possibly at position two.

Put $N_k=|V_k|$. The following bounded corrections give an exactly doubling clock:
\begin{equation}\label{eq:effectiveclock}
\begin{array}{c|cc|cc}
\text{map}&N_{2j+1}&N_{2j+2}&\Lambda_{2j}-N_{2j}&\Lambda_{2j+1}-N_{2j+1}\\\hline
\mathcal A&2N_{2j}-2&4N_{2j}-2&-2/3&2/3\\
\mathcal B&2N_{2j}+2&4N_{2j}+4&4/3&2/3\\
\mathcal S&2N_{2j}&4N_{2j}+2&2/3&4/3
\end{array}
\end{equation}
In all cases $\Lambda_{k+1}=2\Lambda_k$, $\Lambda_k>0$, and $|N_k-\Lambda_k|<2$. Define
\[
 u_k(x)=\Lambda_k^{-1}h_{V_k}(\Lambda_k x)
 \quad(0\le x\le N_k/\Lambda_k),
\]
with linear interpolation and zero extension outside the path. The tiny difference between $N_k$ and $\Lambda_k$ will be removed at the end.

\subsection{An averaging identity with a nonnegative correction}
Each balanced half-step is an ordinary $T_b$ output followed by one or more of the following operations: remove an initial $01$, prepend $01$, or insert a zero in the final descent and append one. Except for the newly prepended excursion and the terminal endpoint, every child grid height has the form
\[
 h_{V_{k+1}}(t)=h_{T_b(V_k)}(t+\delta)+r,
 \qquad |\delta|\le2,\quad r\in\{0,1\}.
\]
Deleting or prepending the balanced excursion only translates the remaining path. After the inserted zero, the height is the previous height at position $t-1$ plus one. These observations also cover the combined deletion and insertion in $\mathcal S$.

Let $\Lambda=\Lambda_k$, $x=t/(2\Lambda)$ and $y=u_{k+1}(x)$. Applying the ordinary tape-head identity to the unsurgered prefix gives
\begin{equation}\label{eq:perturbedaverage}
 y=\frac{u_k(x+y+e_+)+u_k(x-y+e_-)}2+\frac{r}{2\Lambda},
 \qquad |e_+|,|e_-|\le\frac3\Lambda,\quad 0\le r\le1.
\end{equation}
In fact $e_+=(\delta-r)/(2\Lambda)+(c-b)/\Lambda$ and
$e_-=(\delta+r)/(2\Lambda)-(c-b)/\Lambda$, where $c$ is the last ordinary output bit. The parent arguments are exact parent grid points. As before, a $T_0$ step can use its appended parent one, assigned height $-1/\Lambda$; this special value is not the zero extension. The new prefix excursion has height at most $1/(2\Lambda)$ and lies within distance $1/\Lambda$ of the left endpoint.

The nonnegative sign of $r$ is important for a lower comparison. A bound on its absolute value alone would not justify the argument below.

\subsection{Coarse upper and interior lower estimates}
\begin{lemma}[Polynomial height bounds]\label{lem:coarseboundary}
There is a constant $C$ such that $u_k\le C/\sqrt{k}$ on the path grids for all sufficiently large $k$. For each fixed $0<d<1/2$, there is a constant $c_d>0$ such that
\[
 u_k(x)\ge \frac{c_d}{\sqrt{k}}
 \qquad(d\le x\le1-d)
\]
at all grid points in that interval for all sufficiently large $k$. The constants may depend on the starting word; $c_d$ may also depend on $d$.
\end{lemma}
\begin{proof}
For a Dyck word of length $N$ put
\[
 C(P)=\max_{\substack{t\in\mathbb Z\\0<t<N}}\frac{h_P(t)^2}{t(N-t)}\le1.
\]
We may also use the resulting inequality between integer points:
$t\mapsto\sqrt{C(P)t(N-t)}$ is concave, so it lies above the
linear interpolation of the endpoint height bounds on each unit
interval. Thus no larger coefficient is needed for the polygonal path.
The parabolic comparison already used in Lemma~\ref{lem:init} gives
$C(T_0P)\le C(P)/(1+C(P))$ and $C(T_1P)\le C(P)$.
Each boundary operation increases this coefficient by at most $O(N^{-1/2})$, with an absolute implied constant. Here are direct bounds for the three operations, for $N\ge16$.

After deleting an initial $01$, the height is $h_P(t+2)$ and the denominator ratio is $(t+2)/t$. For $t\ge\sqrt N$ the new coefficient is at most $(1+2/\sqrt N)C(P)$; for $t<\sqrt N$ the Dyck bound $h(t)\le t$ gives at most $2/\sqrt N$. Prepending $01$ gives at most $\max(C(P),1/(N+1))$. For $E$, after the insertion set $v=t-1$. The new squared height is $(h_P(v)+1)^2$ and its denominator is $(v+1)(N+1-v)\ge N+1$. Using
\[
 (H+1)^2\le(1+N^{-1/2})H^2+1+\sqrt N
\]
shows an increase of at most $3/\sqrt N$; before the insertion the denominator only increases.

Consequently the full-step coefficients satisfy
\[
 c_{j+1}\le\frac{c_j}{1+c_j}+O(2^{-j}),\qquad 0\le c_j\le1.
\]
To see explicitly that $c_j=O(1/j)$, choose $J_0$ so that the error at $J_0+t$ is at most $2/((t+3)(t+4))$ for all $t\ge0$. Induction gives $c_{J_0+t}\le2/(t+2)$: the contraction sends this bound to $2/(t+4)$, and the error raises it to at most $2/(t+3)$. The half-step estimates follow as well. Since $N_k/\Lambda_k\to1$, this proves the upper bound.

For the lower bound, fix $a_0>0$ small compared with $d$, and start at a sufficiently late half-step $K$. Bulk positivity gives a positive height at every grid point in $[a_0,1-a_0]$. Put $\alpha_K=1/\Lambda_K$, $a_K=a_0$, $b_K=1-a_0$ and, for $k\ge K$, set
\begin{equation}\label{eq:shrinksine}
\begin{gathered}
 \delta_k=3/\Lambda_k,\quad
 a_{k+1}=a_k+\delta_k,\quad b_{k+1}=b_k-\delta_k,\quad w_k=b_k-a_k,\\
 \alpha_{k+1}=\alpha_k\frac{w_{k+1}}{w_k}
 \cos\!\left(\frac{\pi(\alpha_k+\delta_k)}{w_k}\right).
\end{gathered}
\end{equation}
Choose $K$ so large that the total endpoint displacement $\sum_{k\ge K}\delta_k=6/\Lambda_K$ is less than $a_0$, all $w_k\ge1/2$, and $\alpha_K+\delta_K$ is small compared with $a_0$.

We claim that on the grid
\[
 u_k(x)\ge\alpha_k
 \left[\sin\!\left(\frac{\pi(x-a_k)}{w_k}\right)\right]_+,
 \qquad a_k\le x\le b_k,
\]
with the right side taken as zero elsewhere. It holds initially because each internal integer height is at least one. Suppose a child fails it. Then $0\le y<\alpha_k$ and $x\in[a_{k+1},b_{k+1}]$. Its parent points in~\eqref{eq:perturbedaverage} are ordinary interior points; the exceptional prefix and external parent are excluded by their distance from this fixed interior interval. Outside the parent's sine interval, the untruncated sine is nonpositive at the possible sampling points, so nonnegativity still supplies the required parent bound.

Write $\bar e=(e_++e_-)/2$ and $\widetilde e=(e_+-e_-)/2$. Sine addition and $r\ge0$ give
\[
 y\ge\alpha_k\sin\!\left(\frac{\pi(x+\bar e-a_k)}{w_k}\right)
 \cos\!\left(\frac{\pi(y+\widetilde e)}{w_k}\right).
\]
Put $q=(x-a_{k+1})/w_{k+1}$. The identity
\[
 \frac{x+\bar e-a_k}{w_k}
 =\frac{w_{k+1}}{w_k}q+
   \left(1-\frac{w_{k+1}}{w_k}\right)
   \frac{\delta_k+\bar e}{2\delta_k}
\]
is a convex combination of two points of $[0,1]$, since
$|\bar e|\le\delta_k$. Concavity of sine on $[0,\pi]$ makes
the first sine at least
$(w_{k+1}/w_k)\sin(\pi q)$.
The cosine is at least the one in \eqref{eq:shrinksine},
contradicting the assumed failure.

Finally, elementary estimates for the cosine and $w_{k+1}/w_k$ give, with $B_k=\alpha_k^{-2}$ and an absolute constant $C_1$,
\[
 B_{k+1}\le(1+C_1\delta_k+C_1\delta_k^2)B_k+C_1.
\]
Both error sums converge, so $B_k=O(k)$ and $\alpha_k\ge c/\sqrt{k}$. Choosing $a_0$ and $K$ so that $[d,1-d]$ lies a positive distance inside every sine interval proves the stated interior lower bound.
\end{proof}

\subsection{Buffered Gaussian barriers}
Use the explicit $f_\eta,g_\eta$ from Section~\ref{sec:gaussian}, with $0<\eta\le1/16$. Extend the same formula for $f_\eta$ to
$[-3\eta/4,1+3\eta/4]$, and extend $g_\eta$ by its affine tails
to the whole line. Let $M_\eta\ge1$ bound both first derivatives
on that interval. We take $x$ in $[-\eta/2,1+\eta/2]$ and all
sampling segments inside the larger interval. The positive $f_\eta$ satisfies $f_\eta f_\eta''=-1$. The lower function is affine outside its two tangent joins and satisfies $g_\eta g_\eta''=-1$ on the central curved part. Its join height is
\[
 v_\eta=(1-4\eta)J(\eta)>0.
\]
Choose buffers $0\le\rho\le\rho_*$, where $0<\rho_*\le\min(v_\eta/4,1/4)$.

We first record the analytic comparison that will be used. Fix $0<\epsilon\le1/4$, put $\gamma_\pm=1\pm\epsilon$, $a=\gamma_\pm/\sqrt D$ and $b=\gamma_\pm/\sqrt{D+1}$. For all sufficiently large $D$, uniformly in the allowed buffers,
\begin{align}
 a\frac{h(x+y)+h(x-y)}2&\le b h(x)
 &&\left(h=f_\eta+\rho,\ b h(x)\le y\le5/\sqrt D\right),\label{eq:analyticupper}\\
 a\frac{h(x+y)+h(x-y)}2&\ge b h(x)
 &&\left(h=g_\eta-\rho,\ 0\le y\le b h(x),\ h(x)>0\right).\label{eq:analyticlower}
\end{align}
For the first inequality use $\gamma_+$, and for the second use $\gamma_-$. Here $x$ ranges over the physical child grid; the upper sampling points lie in the fixed extended domain.

Here is a proof, including the small lower heights. In the upper case $h''\le-1/h$ and $h$ has a uniform positive lower bound. Twice integrating the second derivative gives
\[
 \frac{h(x+y)+h(x-y)}2
 \le h(x)-\frac{y^2}{2h(x)(1+O_\eta(D^{-1/2}))}.
\]
For the lower case, if $0<h(x)\le v_\eta/4$, then $g_\eta(x)\le v_\eta/2$, a fixed distance from a curved join. The small sampling segment is affine, so its average is exactly $h(x)$. This handles heights arbitrarily close to zero. Otherwise $h(x)>v_\eta/4$, the segment stays positive for large $D$, and $h''\ge-1/h$ almost everywhere. The continuous first derivative at the joins gives
\[
 \frac{h(x+y)+h(x-y)}2
 \ge h(x)-\frac{y^2}{2h(x)(1-O_\eta(D^{-1/2}))}.
\]
Now $b/a=1-1/(2D)+O(D^{-2})$ and $b^2=\gamma_\pm^2/D+O(D^{-2})$. The strict gaps $\gamma_+^2>1$ and $\gamma_-^2<1$ dominate the $O_\eta(D^{-3/2})$ errors. This proves~\eqref{eq:analyticupper}--\eqref{eq:analyticlower} with a threshold depending only on $\eta,\epsilon$, not on $\rho$.

We next propagate the barriers despite the nonsymmetric grid shifts. In a step with parent scale $\Lambda$, increase the buffer by
\begin{equation}\label{eq:bufferincrement}
 \Delta\rho=\frac{6M_\eta+2\sqrt{D+1}}{\Lambda}.
\end{equation}
The step is used only when $\rho+\Delta\rho\le\rho_*$; the total
budget in the proof below ensures this condition at every iteration.
Choose the common late-level threshold also to ensure
\[
 \Lambda\ge\sqrt D,\qquad
 \frac5{\sqrt D}+\frac3\Lambda<\frac\eta4,\qquad
 \left|\frac{N_{k+1}}{2\Lambda}-1\right|<\frac\eta4.
\]
These inequalities place the physical child interval and all sampling
segments in the extended domains above. The positive support of the
lower barrier is at distance at least $\eta$ from the endpoints, so
its failure samples are ordinary interior parents.

Assume the parent upper bound $u_k\le a(f_\eta+\rho)$, and suppose the child violates $y\le b(f_\eta+\rho+\Delta\rho)$.
Since $f_\eta\le(1+2\eta)/\sqrt{2\pi}<1/2$ on its extended
domain, $\rho\le1/4$, and $\gamma_+\le5/4$, the parent bound
and~\eqref{eq:perturbedaverage} give
\[
 y\le\frac{15}{16\sqrt D}+\frac1{2\Lambda}
 <\frac2{\sqrt D}<\frac5{\sqrt D}.
\]
The appended parent, when used, has negative height and obeys the
same upper estimate. Replacing the two shifted arguments by
$x+y,x-y$ costs at most $3aM_\eta/\Lambda$.
Equation~\eqref{eq:analyticupper} then gives
\[
 y\le b(f_\eta(x)+\rho)+3aM_\eta/\Lambda+1/(2\Lambda)
 \le b(f_\eta(x)+\rho+\Delta\rho),
\]
a contradiction. The last inequality uses $a/b<2$.

Similarly, a failure of the lower bound $y\ge b(g_\eta-\rho-\Delta\rho)$ has $g_\eta(x)-\rho>0$ and $y<b(g_\eta(x)-\rho)$. The positive support stays away from the endpoints; the small failure height excludes the external parent. Since $r\ge0$, equation~\eqref{eq:analyticlower} gives
\[
 y\ge b(g_\eta(x)-\rho)-3aM_\eta/\Lambda
 \ge b(g_\eta(x)-\rho-\Delta\rho),
\]
again a contradiction. Where the proposed lower bound is nonpositive, nonnegativity suffices. The prefix excursion and the thin physical endpoint strips have heights $O(1/\Lambda)$; their upper bounds follow from the positive floor of $f_\eta$, and their lower bounds are nonpositive. The appended parent height $-1/\Lambda$ also satisfies the upper bound. This accounts for every exceptional case.

\begin{proof}[Proof of Theorem~\ref{thm:boundarygaussian}]
Fix $\eta,\epsilon$ and choose a buffer budget satisfying
$0<\rho_*\le\min(v_\eta/4,\epsilon)$. Put
\[
 m_\eta=\min_{[0,1]}f_\eta>0,\qquad
 G_\eta=\max_{[0,1]}(g_\eta)_+>0.
\]
Take $C,c_\eta>0$ from
Lemma~\ref{lem:coarseboundary}, using an interior interval containing
the positive support of $g_\eta$. Choose fixed $c_+,c_->0$ with
\[
 \sqrt{c_+}\le\frac{(1+\epsilon)m_\eta}{2C},
 \qquad
 \sqrt{c_-}\ge\frac{(1-\epsilon)G_\eta}{c_\eta}.
\]
For every sufficiently late $K$, the comparisons hold with
$D_+=c_+K$, $D_-=c_-K$ and zero initial buffers. The factor two in
the upper choice also covers the $O(\Lambda_K^{-1})$ extension
of the physical interval; continuity preserves a lower bound
$m_\eta/2$ there.

As $K$ increases, both denominators exceed the analytic threshold, and the total future increments~\eqref{eq:bufferincrement} satisfy
\[
 \sum_{t=0}^{\infty}
 \frac{6M_\eta+2\sqrt{D_\pm+t+1}}{2^t\Lambda_K}
 =O_\eta\!\left(\frac{1+\sqrt{D_\pm}}{\Lambda_K}\right)\longrightarrow0.
\]
Choose $K$ so that each sum is at most $\rho_*$. All endpoint size conditions also hold from then onward, because $\Lambda$ doubles while $D$ increases by one. Iteration yields
\[
 \frac{(1-\epsilon)(g_\eta-\rho_k^-)}{\sqrt{k-K+D_-}}
 \le u_k\le
 \frac{(1+\epsilon)(f_\eta+\rho_k^+)}{\sqrt{k-K+D_+}},
 \qquad 0\le\rho_k^\pm\le\rho_*.
\]
The lower function may be replaced by its positive part. For fixed $K$, multiplying by $\sqrt{k}$ makes both denominator ratios tend to one. The original barrier estimates then give
\[
 \limsup_{k\to\infty}\|\sqrt{k}\,u_k-J\|_\infty
 \le 3\sqrt\eta+\epsilon+(1+\epsilon)\rho_*.
\]
The grid conclusion extends uniformly by interpolation: its mesh is $1/\Lambda_k$, the scaled paths have Lipschitz constant $\sqrt{k}$, and $J$ is uniformly continuous. Let $\eta,\epsilon$ tend to zero. Finally $N_k/\Lambda_k=1+O(1/\Lambda_k)$, and the endpoint strips have scaled height $O(\sqrt{k}/\Lambda_k)$. Rescaling from $\Lambda_k$ to $N_k$ proves the theorem on the original word interval.
\end{proof}

\subsection{The limiting profile of the actual perturbed recursion}
Let $U$ have original sign-group signature $(c_0,\ldots,c_{R-1})$. For $R\ge3$ define
\[
 (w_0,\ldots,w_{R-1})=(6c_0+1,6c_1,\ldots,6c_{R-2},6c_{R-1}-2),
 \qquad W=\sum_iw_i=6M-1.
\]
For $R=1$ set $w_0=W=1$. Put $\rho_i=w_i/W$, $B_i=\sum_{r<i}\rho_r$, and define
\begin{equation}\label{eq:newGaussianprofile}
 \mathcal H_\rho(x)=(-1)^i\rho_i
 J\!\left(\frac{x-B_i}{\rho_i}\right)
 \quad\text{for }B_i\le x\le B_i+\rho_i.
\end{equation}

\begin{theorem}[Gaussian profiles for the positive single-edit solutions]\label{thm:positiveGaussian}
For every solution of Theorem~\ref{thm:positivefamily}, its exact odd words $P_j$ and even words $W_j$ satisfy
\begin{align*}
 \left\|\frac{\sqrt{2j}}{L_j}h_{P_j}(L_j\,\cdot)-\mathcal H_\rho\right\|_\infty&\longrightarrow0,\\
 \left\|\frac{\sqrt{2j+1}}{2L_j+1}h_{W_j}((2L_j+1)\,\cdot)-\mathcal H_\rho\right\|_\infty&\longrightarrow0.
\end{align*}
In particular,
\begin{equation}\label{eq:newlineargrowth}
 q(n)=\frac n2+O_U\!\left(\frac n{\sqrt{\log n}}\right),
 \qquad q(n)/n\longrightarrow\frac12.
\end{equation}
\end{theorem}
\begin{proof}
The first and last positive groups obey the boundary-map theorem, and the interior groups obey the ordinary alternating-phase theorem. For one group use $\mathcal S$. Corollary~\ref{cor:positivewidths} gives the limiting proportions $\rho_i$; their finite-level errors are $O_U(4^{-j})$. Multiplying each local Gaussian profile by its width fraction and placing it on its own interval proves uniform convergence for the whole odd word. Uniformity at moving joins follows from continuity of $J$, its zero endpoint values, and positivity of the limiting fractions.

The same argument applies at the balanced intermediate half-step. That intermediate whole word is $Z_j=W_j[2:]1$. Away from the first two symbols, $h_{W_j}(t)=h_{Z_j}(t-2)$; the remaining length and height differences are bounded. These differences disappear after the stated normalization, proving the even-word assertion, despite the small initial negative excursion and final excess zero of $W_j$.

The upper estimate in Lemma~\ref{lem:coarseboundary} and its ordinary analogue bound all relevant word heights by $O_U(L_j/\sqrt j)$. The core formulas give deviations from $m/2$ equal to a signed half-height plus $O(j)$; $X-F$ and $Y-G$ are bounded. Reconstruction, $m\asymp L_j$, and $j\asymp\log n$ give~\eqref{eq:newlineargrowth}.
\end{proof}

The convergence can also be stated directly for every residue row. For $r\in\{0,\ldots,5\}$ put
\[
 n_{j,r}^{\rm o}(x)=6(s_j+\lfloor L_jx\rfloor)+r,\qquad
 n_{j,r}^{\rm e}(x)=6(e_j+\lfloor(2L_j+1)x\rfloor)+r.
\]
Uniformly for $0\le x\le1$,
\begin{align}
 \frac{\sqrt{2j}}{3L_j}\left(q(n_{j,r}^{\rm o}(x))-\frac{n_{j,r}^{\rm o}(x)}2\right)
 &\longrightarrow(-1)^r\mathcal H_\rho(x),\label{eq:qgaussianodd}\\
 \frac{\sqrt{2j+1}}{3(2L_j+1)}\left(q(n_{j,r}^{\rm e}(x))-\frac{n_{j,r}^{\rm e}(x)}2\right)
 &\longrightarrow(-1)^{r+1}\mathcal H_\rho(x).\label{eq:qgaussianeven}
\end{align}
Indeed $F-m/2$ and $G-m/2$ have opposite half-height signs on each block, reversed between odd and even blocks. The $O(j)$ clock offsets, the sparse unit defects, the floor, and the bounded row shifts all vanish under these normalizations. This proves Gaussian convergence for the actual delayed recursion, not just its auxiliary words.

\subsection{A worked three-arch example}\label{sec:workedexample}
Take $U=011001$. Its heights are $(0,1,0,-1,0,1,0)$, so
$M=3$ and the original signature is $(1,1,1)$.
Prescribe the canonical prefix through $H_3=77$.
Since $F_U(11)=3+o_U(5)=5$, its edited entry is
\[
 Q_U(63)=6F_U(11)+3=33,\qquad q(63)=39.
\]
All other prescribed entries retain their canonical values.

The first generated term does not yet read the changed entry.
Using $q(75)=45$ and $q(72)=37$, the recurrence gives
\[
 q(78)=q(33)+q(41)-1=21+23-1=43.
\]
The change is read at $n=128$: here $q(125)=65$ and $q(122)=67$, hence
\[
 q(128)=q(63)+q(61)-1=39+35-1=73,
\]
whereas the canonical value is $33+35-1=67$.

The word construction explains the subsequent infinite evolution.
Execution of the strict machines gives
\[
 R=T_0(U)=010111000101,\qquad
 P_0=01\,T_1(R[0:10])=0100110011110101000011.
\]
The first ten, next eight, and last four symbols of $P_0$ form its
three sign groups, so its signature is $(5,4,2)$.
The modified width recurrence is
\[
 (a_0,a_1,a_2)\longmapsto(4a_0-1,\,4a_1,\,4a_2+2).
\]
The first two odd blocks are therefore
\[
\begin{array}{c|r|r|c}
 j&s_j&L_j&(a_0^{(j)},a_1^{(j)},a_2^{(j)})\\ \hline
 0&21&22&(5,4,2)\\
 1&88&90&(19,16,10)
\end{array}
\]
and solving the affine recurrence gives
\[
 (a_0^{(j)},a_1^{(j)},a_2^{(j)})
 =\left(\frac{14\cdot4^j+1}{3},
         4\cdot4^j,
         \frac{8\cdot4^j-2}{3}\right),
 \qquad L_j=\frac{68\cdot4^j-2}{3}.
\]
Thus the original equal width proportions become
$\rho=(7,6,4)/17$. Theorem~\ref{thm:positiveGaussian} identifies
the complete limit:
\[
 \mathcal H_\rho(x)=
 \begin{cases}
 \dfrac7{17}J(17x/7),&0\le x\le7/17,\\[2pt]
 -\dfrac6{17}J((17x-7)/6),&7/17\le x\le13/17,\\[2pt]
 \dfrac4{17}J((17x-13)/4),&13/17\le x\le1.
 \end{cases}
\]
The initial excursion $01$ remains present in every $P_j$, but its
normalized height vanishes while the three macroscopic arches converge
uniformly. Corollary~\ref{cor:norecapture} nevertheless excludes
eventual equality with every translated canonical solution.
For comparison, the seed $01$ has only one sign group; its edit at
$q(15)$ has the limiting profile $J$.

\subsection{Finite profiles}
The following sampled errors use 1001 equally spaced points and the proved normalization $\sqrt{2j}$; they are not certified suprema or rate estimates.
\begin{center}
\begin{tabular}{lrrr}
\toprule
Original signature / limit weights&$j$&Odd word length&Sampled maximum error\\
\midrule
$(1)$ / $(1)$&10&6,990,506&0.060290\\
$(1,1,1)$ / $(7,6,4)$&9&5,941,930&0.035178\\
$(3,2,4)$ / $(19,12,22)$&8&4,631,210&0.023220\\
\bottomrule
\end{tabular}
\end{center}
Finite clock shifts, such as replacing $\sqrt{2j}$ by $\sqrt{2j+3}$, can noticeably improve these finite plots; both normalizations have the same limit. No sharp rate or second-order clock correction is inferred here.

\section{General initial words for delays \texorpdfstring{$(1,2)$}{(1,2)}}\label{sec:unitdelay}
Here the recurrence is explicitly
\begin{equation}\label{eq:unitrec}
 q(n)=q(n-q(n-1))+q(n-q(n-2))-(-1)^n.
\end{equation}
The forcing convention is the one used in the odd-arch preprint~\cite{odd}, denoted [O] in this section. That preprint treats special initial words $(10)^{p-1}01$. Its strict machines and shifted-height Gaussian comparison extend substantially further. We extend the construction to general words and determine the resulting arithmetic restriction on arch widths.

\subsection{Every balanced word ending in one gives a global solution}
For a balanced word $P$ beginning in zero and ending in one, define
\[
 S_+(P)=I_0(0P1,P),\qquad
 S_-(P)=I_0(P,P[1:-1]).
\]
The strict machine $I_0$ is the one defined in Section~\ref{sec:general}. By [O, Lemma~2.2], both maps are causal, balanced, and begin in zero and end in one; their lengths are $2|P|+2$ and $2|P|-2$. Moreover $S_+$ is defined for every balanced word ending in one, even if its first symbol is one. Neither statement requires a Dyck seed.

Let $U$ be any balanced word of length $2M$ ending in one, where $M\ge1$. Set $U_1=U$, and apply $S_+$ at odd levels and $S_-$ at even levels. Define
\begin{equation}\label{eq:unitclock}
\begin{gathered}
 c=3M+1,\quad
 L_k=\frac{c2^k+2(-1)^k}{3},\quad
 a_k=\frac{c2^k-3-(-1)^k}{6},\\
 d_k=M-2+\left\lfloor\frac{k-1}{2}\right\rfloor,\qquad
 s_k=2a_k-d_k.
\end{gathered}
\end{equation}
Thus $s_1=M+2$, $s_2=3M+2$. For $1\le m<s_1$ put
$F(m)=G(m)=\min(m-1,M-1)$. On the subsequent blocks define
\begin{align}
 F(s_k+t)&=a_k+o_{U_k}(t),&
 G(s_k+t)&=a_k+z_{U_k}(t)
 &&(k\text{ odd},\ 0\le t\le L_k),\label{eq:unitodd}\\
 F(s_k+t)&=a_k+z_{U_k}(t),&
 G(s_k+t)&=a_k+o_{U_k}(t+1)
 &&(k\text{ even},\ 0\le t<L_k).\label{eq:uniteven}
\end{align}
Finally put
\begin{equation}\label{eq:unitreconstruct}
 q_U(2m-1)=2F(m)+1,\qquad q_U(2m)=2G(m)+1.
\end{equation}

\begin{theorem}[General initial words for delays $(1,2)$]\label{thm:unitgeneral}
For every such $U$, prescribe the entire word-defined prefix through
$H=6M+4$, and impose~\eqref{eq:unitrec} from $H+1$ onward.
This gives exactly the infinite sequence~\eqref{eq:unitreconstruct}. Its parents are positive and strictly backward, and
\[
 1\le q_U(n)\le n,\qquad
 q_U(n+2)-q_U(n)\in\{0,2\}\quad(n\ge1).
\]
Both parity subsequences attain every positive odd integer, with finite multiplicity.
The prefix length $H$ is sufficient; no minimality is asserted.
\end{theorem}
\begin{proof}
The first plus map is strict by the enlarged domain just stated; all subsequent maps have the usual endpoint conditions. The clock identities
\[
 a_{k+1}=a_k+L_k/2,\qquad
 s_{k+1}-s_k=L_k-\1_{\{k\ {\rm even}\}},\qquad
 s_k-a_k=s_{k-1}\quad(k\ge2)
\]
show that the definitions agree at the shared endpoints. The first even word begins in zero; all words end in one. These facts check the shifted count in~\eqref{eq:uniteven} at both ends. At $s_1$ both cores rise from $M-1$ to $M$. Thus they have zero-or-one increments and are unbounded, with
\[
 0\le F(m),G(m)\le m-1,\qquad
 1\le F(m),G(m)\le m-2\quad(m\ge\max(3,M+1)).
\]
For $M=1$ the last lower bound starts at $m=3$, since $F(2)=G(2)=0$; all uses of this lower bound below have $m>s_2\ge5$. Reconstruction gives the positivity, upper bound, and two-step law.

For completeness, the exact identities needed for the recurrence are
\begin{align}
 F(m)&=G(m-G(m-1)-1)+G(m-F(m-1)-1)+1,\label{eq:unitcoreF}\\
 G(m)&=F(m-F(m))+F(m-G(m-1)).\label{eq:unitcoreG}
\end{align}
They hold for $m>s_2$. Here is the seed-independence check on the proof of [O, Proposition~3.1]. Fix a child block, let $P$ be the parent word of length $\ell$, and put $p(t)=o_P(t)$. For a child prefix of length $t$, abbreviate its counts to $o,z$ and its previous counts to $o_-,z_-$. The two argument pairs, relative to the parent start, are
\[
\begin{array}{c|c|c|c}
\text{child}&\text{map}&F\text{-identity}&G\text{-identity}\\\hline
\text{odd}&S_-&(o_-,z_-)&(z,o_-+1)\\
\text{even}&S_+&(z-1,o_-)&(o,z)
\end{array}
\]
For an odd child, the two machine count identities are
\[
 o(t)=p(z_-+1)+p(o_-+1),\qquad
 p(z)+p(o_-+1)=o_-.
\]
For an even child, extend the count only to the appended terminal symbol by
$\widehat p(\ell+1)=p(\ell)+1$ and $\widehat p=p$ on $[0,\ell]$. The identities are
\[
 o(t)=\widehat p(z_-)+p(o_-),\qquad
 p(z-1)+p(o_-)=o_-.
\]
All four follow by counting ones at the two tape heads; when the current bit is one, the zero-tape head is parked immediately after a one. They do not assume symmetry, primitivity, or a special formula for $U$.

For the odd child, substituting the parent even-block formulas proves both core identities; all coordinates lie in $[0,\ell-1]$. For the even child, substitute the parent odd-block formulas and use the first count identity also at $t+1$ for~\eqref{eq:unitcoreG}. The possible additional coordinate $\ell+1$ satisfies
$F(s_{\rm parent}+\ell+1)=\ell+1$ directly from the child's first zero. It is a strictly earlier point whenever it is used. This checks the complete range, including the final even coordinate and the first child of the arbitrary original word.

The stated core bounds put every inner core index in $[1,m-1]$ in this range. Equations~\eqref{eq:unitcoreF}--\eqref{eq:unitcoreG} are exactly the odd and even rows of~\eqref{eq:unitrec}. Since $H=2s_2$, they prove the recurrence at every required index. The earlier values are prescribed, so no shorter-prefix bridge is needed. Finally the unbounded zero-or-one cores visit every nonnegative integer finitely often.
\end{proof}

\subsection{One step reveals all persistent primitive arches}
The unit-delay maps behave differently from the delayed maps. For balanced endpoint words $P,Q$,
\begin{equation}\label{eq:unitsplit}
 S_-(PQ)=S_-(P)\,10\,S_-(Q).
\end{equation}
Indeed, after completing $S_-(P)$, the machine is in state one. It emits the leftover terminal one of $P$ followed by the initial zero of $Q$ on that tape. The remaining tapes are $Q$ and its interior, in state zero.
Consequently, if a Dyck word has primitive factorization $D_1\cdots D_r$, then
\[
 S_-(D_1\cdots D_r)
   =S_-(D_1)\,10\,S_-(D_2)\cdots10\,S_-(D_r).
\]
Both maps preserve primitive Dyck words, and $S_+$ sends every nonempty Dyck word to a primitive one: its interior height is $1+h_P(i-1)+h_P(j)>0$, with the final exhausted-tape case handled by the remaining length.

The signed transport identities from [O, Lemma~2.4] are
\[
 S_\sigma(P\overline R S)
 =S_\sigma(P)\,\overline{S_{-\sigma}(R)}\,S_\sigma(S).
\]
They hold for balanced words with the stated endpoints. For a word beginning in one there is also the exact initial rule
\begin{equation}\label{eq:unitinitialnegative}
 S_+(\overline D S)=01\,\overline{S_-(D)}\,S_+(S).
\end{equation}
The first two emissions are $01$. Swapping the tapes and complementing the next segment gives $S_-(D)$; the final zero of $\overline D$ supplies the initial zero for the remaining plus machine.

\begin{proposition}[Primitive stabilization and explicit weights]\label{prop:unitweights}
For every seed of Theorem~\ref{thm:unitgeneral}, $U_2=S_+(U)$ is an alternating concatenation of primitive signed Dyck words, starting and ending positive. Its number of arches is preserved at every later level.

Their limiting relative widths are obtained from $U$ as follows. Decompose $U$ into maximal groups of excursions of the same sign.
\begin{enumerate}
\item A positive group of semilength $a$ contributes one positive weight $3a+1$.
\item A negative group whose primitive excursions have semilengths $b_1,\ldots,b_r$ contributes the alternating list
\[
 (3b_1-1),\ 1,\ (3b_2-1),\ 1,\ \ldots,\ 1,\ (3b_r-1),
\]
starting and ending negative.
\item If $U$ begins in one, prepend one positive weight $1$.
\end{enumerate}
The resulting positive integer weights $w_0,\ldots,w_{R-1}$ have sum $3M+1$, and the limiting fractions are $\rho_i=w_i/(3M+1)$.
\end{proposition}
\begin{proof}
Apply signed transport group by group. A positive group becomes a single primitive plus output. A negative group undergoes the complemented splitting~\eqref{eq:unitsplit}: the negative primitive images are separated by positive unit excursions. Rule~\eqref{eq:unitinitialnegative} deals with a negative beginning. This proves stabilization in one step.

Let $\epsilon_i=(-1)^i$ be the sign of a resulting arch, and $\ell_{i,k}$ its length at level $k\ge2$. Its underlying positive Dyck word follows the global phase for $\epsilon_i=1$ and the opposite phase for $\epsilon_i=-1$. Hence
\[
 \ell_{i,k+1}=2\ell_{i,k}+2\epsilon_i(-1)^{k+1},\qquad
 B_{i,k}=\ell_{i,k}+\frac23\epsilon_i(-1)^{k+1},\qquad
 B_{i,k+1}=2B_{i,k}.
\]
At level two, a positive original group of semilength $a$ gives
$B_{i,2}=4a+4/3$; a negative primitive excursion of semilength $b$ gives
$B_{i,2}=4b-4/3$; and a new positive unit gives $B_{i,2}=4/3$.
Thus $B_{i,2}=4w_i/3$. The total is $L_2-2/3=4(3M+1)/3$.
Taking ratios gives the asserted fractions, with finite-level error $O_U(2^{-k})$.
\end{proof}

For example, $S_-(0101)=011001$: two touching positive excursions generate a negative arch between them. Thus the delayed rule that only maximal initial sign groups matter cannot be imported unchanged.

\subsection{Gaussian universality and arithmetic restrictions}
\begin{lemma}[Arbitrary primitive unit-delay seed]\label{lem:unitprimitiveGaussian}
Start with any nonempty primitive Dyck word and iterate $S_+,S_-$ alternately in either phase. If $P_k$ is the word after $k$ steps and $\ell_k=|P_k|$, then
\[
 \left\|\frac{\sqrt{k}}{\ell_k}h_{P_k}(\ell_k\,\cdot)-J\right\|_\infty\longrightarrow0.
\]
\end{lemma}
\begin{proof}
We apply the shifted-height argument of \cite[Section~4]{odd} with a seed-dependent initialization. Let $\sigma_k\in\{1,-1\}$ denote the map to be applied next and set
\[
 \varepsilon_k=-\sigma_k/3,\quad
 B_k=\ell_k-2\varepsilon_k,\quad
 v_k(x)=\frac{h_{P_k}(B_kx+\varepsilon_k)-\varepsilon_k}{B_k}.
\]
Use the linear extensions $h(t)=t$ to the left and $h(t)=\ell_k-t$ to the right when needed. Primitivity gives $v_k\ge0$ on $[0,1]$, with zero endpoints, and the corrected length doubles exactly.
At every nonempty child prefix, the head counts give
\[
 y=v_{k+1}(x)=
 \frac{v_k(x+y+\delta)+v_k(x-y-\delta)}2,\qquad
 \delta=\frac{2c-1-\varepsilon_k}{2B_k},\quad |\delta|\le B_k^{-1}.
\]
Here $c$ is the last bit. The proof uses only the two tapes and their endpoints. Its external-parent case is $y=1-x$, and its empty or full internal boundary pieces have height $O(B_k^{-1})$. These are exactly the cases in [O, Lemma~4.2], independent of the special elementary seed.

For the upper initialization choose $K$ with $B_K\ge4$ and
put $b_K=1$. The shifted path is nonnegative, $1$-Lipschitz,
and zero at its endpoints, so
$v_K\le1/2\le b_K[1+x(1-x)]$.
For completeness, the quadratic comparison of
\cite[Lemma~4.3]{odd} propagates this bound with
$b_{k+1}=b_k/(1+b_k^2/32)$. Its small-shift condition
$B_k^{-1}\le b_k/4$ holds initially and persists, because
$B_k$ doubles and $b_{k+1}\ge(32/33)b_k$.
Write $b=b_k$, $b'=b_{k+1}$, and $q(x)=1+x(1-x)$.
At an internal child failure, $y>b'q(x)\ge(32/33)b$, so
$|y+\delta|>b/2$. The exact average gives
\[
 y\le b\{q(x)-(y+\delta)^2\}
   <bq(x)-b^3/4<b'q(x),
\]
where the last inequality uses $q(x)\le5/4$ and
$b-b'\le b^3/32$. External parent values are negative and
satisfy the upper comparison as well. The internal empty and full
child prefixes have height $1/(6B_k)\le b/24<b'$.
They therefore satisfy the bound directly.
Finally,
\[
 b_{k+1}^{-2}-b_k^{-2}=\frac1{16}+\frac{b_k^2}{1024}
\]
is bounded above and below by positive constants. Interpolation
against the concave quadratic proves $v_k\le C/\sqrt{k}$.

At a sufficiently late fixed level $K$, every internal raw grid height is at least one. After the shift, every shifted grid point lying in $[0,1]$ has either height at least $1/(3B_K)$ or is a linear endpoint piece. Increase $K$ until $B_K\ge16$, choose $\alpha_K=1/(4B_K)$, and propagate it by
\[
 \alpha_{k+1}=\alpha_k\cos\bigl(\pi(\alpha_k+B_k^{-1})\bigr).
\]
The sine addition identity excludes a failure with two internal parents. An external parent gives $y=1-x\ge\sin(\pi x)/\pi$, and the reflected inequality handles the other linear endpoint piece. As in the earlier sine estimates, $\alpha_k^{-2}=O(k)$: its increment is bounded by a constant plus $O(B_k^{-2})\alpha_k^{-2}$, with a summable coefficient.

Thus $v_k$ has both an $O(k^{-1/2})$ upper bound and a positive $k^{-1/2}$ sine lower bound. The upper and lower Gaussian comparisons of [O, Lemma~4.6] use only the displayed averaging identity, the external-parent rule, and $B_k\ge D^3$. Initialize them at a late $K$ with denominators $D_+=c_+K$, $D_-=c_-K$ using these coarse bounds. The length condition persists because $B_k$ doubles. Their denominators subsequently increase by one, so multiplication by $\sqrt{k}$ and approximation of $J$ by the barriers give uniform convergence. The bounded coordinate and height shifts disappear after normalization. This proves the claim for every primitive seed and either phase.
\end{proof}

\begin{theorem}[Complete Gaussian profile for the general $(1,2)$ family]\label{thm:unitGaussian}
Use the weights in Proposition~\ref{prop:unitweights} and form $\mathcal H_\rho$ as in~\eqref{eq:newGaussianprofile}. Then
\[
 \left\|\frac{\sqrt{k}}{L_k}h_{U_k}(L_k\,\cdot)-\mathcal H_\rho\right\|_\infty
 \longrightarrow0,\qquad
 q_U(n)=\frac n2+O_U\!\left(\frac n{\sqrt{\log n}}\right).
\]
For a direct sequence formulation put $n_{k,r}(x)=2(s_k+\lfloor L_kx\rfloor)-r$, $r\in\{0,1\}$. Uniformly for $0\le x\le1$,
\[
 (-1)^{k+1+r}\frac{\sqrt{k}}{L_k}
 \left(q_U(n_{k,r}(x))-\frac{n_{k,r}(x)}2\right)
 \longrightarrow\mathcal H_\rho(x).
\]
\end{theorem}
\begin{proof}
Apply Lemma~\ref{lem:unitprimitiveGaussian} to the finitely many persistent primitive arches and use their exact corrected clocks. Their fractions converge with error $O_U(2^{-k})$. Continuity of $J$ at its zero endpoints gives uniform convergence across the moving joins. Formulas~\eqref{eq:unitodd}--\eqref{eq:unitreconstruct} express $q_U(n)-n/2$ as the appropriate signed height plus $O_U(k)$. Bounded shifts and the single-point difference between an even word length and its core interval contribute only $O(1)$. Since $n\asymp_U2^k$, both sequence assertions follow.
\end{proof}

\begin{corollary}[Which rational width ratios occur?]\label{cor:unitratios}
Let $(a_0,\ldots,a_{R-1})$ be a positive integer vector with greatest common divisor one, where $R$ is odd. It occurs as the ordered limiting width ratio of this general-word family if and only if
\begin{equation}\label{eq:unitcongruence}
 a_i\equiv(-1)^i a_0\pmod3,\qquad 3\nmid a_0.
\end{equation}
For every fixed odd $R$, the realizable normalized width vectors are dense in the positive simplex. Exact equality of a positive and a negative arch width is impossible within this family.
\end{corollary}
\begin{proof}
The explicit weights satisfy $w_i\equiv(-1)^i\pmod3$. Writing $w_i=d a_i$, the divisor $d$ is invertible modulo three, proving necessity.
Conversely choose $d>0$ in the residue class $d a_0\equiv1\pmod3$, sufficiently large that all positive-sign weights $w_i=d a_i$ are at least four. For even $i$ choose a primitive positive excursion of semilength $(w_i-1)/3$; for odd $i$ choose a primitive negative excursion of semilength $(w_i+1)/3$. Concatenate these excursions to obtain $U$. Proposition~\ref{prop:unitweights} gives exactly the chosen weights. For density, approximate any positive vector by large integer weights in the required residue classes and normalize. The two different residue classes prohibit equal opposite-sign weights.
\end{proof}

\begin{center}
\begin{tabular}{lcl}
\toprule
Initial word $U$&Sufficient $H$&Limiting width ratio\\
\midrule
$01$&10&$1$\\
$1001$&16&$1:2:4$\\
$011001$&22&$4:2:4$\\
$01011001$&28&$7:2:4$\\
$01110001$&28&$4:5:4$\\
$01101001$&28&$4:2:1:2:4$\\
\bottomrule
\end{tabular}
\end{center}
The $1001$ row recovers the known three-arch word orbit. The other ratios illustrate the broader family. In particular the equal three-arch ratio $1:1:1$ and the delayed modified ratio $7:6:4$ cannot occur in this unit-delay word class. This obstruction is not a classification of all possible initial prefixes for~\eqref{eq:unitrec}.

\subsection{The role of the recurrence start}
\begin{corollary}[Exactly $2M+2$ never-read coordinates]\label{cor:unitinvisible}
In the construction with the full prescribed prefix through $H=6M+4$, precisely the indices $1,\ldots,2M+2$ are never read as parents after $H$. Their prescribed values may be replaced independently by arbitrary positive values without changing any generated value after $H$.
\end{corollary}
\begin{proof}
At $n=H+1$ the two parents are $2M+4,2M+4$; at $n=H+2$ they are $2M+3,2M+5$. The two-step law makes each parent index nondecreasing in steps of zero or two along either parity of $n$. Their divergence also follows directly from the clocks:
at $n=2s_k-r$, $r\in\{0,1\}$, the relevant core values are
$a_k+O(1)$, so both parents equal
$2(s_k-a_k)+O(1)=2s_{k-1}+O(1)\to\infty$.
Monotonicity extends this to each whole parity ray. Thus the first odd parent ray hits every even index from $2M+4$ onward, and the first even parent ray hits every odd index from $2M+3$ onward. This proves the exact never-read set. These coordinates precede the final two prescribed values; induction therefore preserves both subsequent selectors and their read values after any of the stated replacements.
\end{proof}

The full-prefix condition matters. It does not make a change at the same coordinate invisible when the recurrence is instead started at a much shorter, special seed.

\section{The positive single-edit family for delays \texorpdfstring{$(1,2)$}{(1,2)}}\label{sec:positiveunit}
We now change one entry in the shorter prescribed prefixes of the odd-arch family. After an explicit finite bridge, the solution enters an ordinary $S_+,S_-$ word orbit. The eventual words are reverse-complements of those of the preceding odd-arch family, and the edit removes two persistent arches.

Write $Q_p$ for the original family in~\cite{odd}. Its prescribed prefix length is $h_2=7$ and $h_p=6p-7$ for $p\ge3$. For clarity, the prefix at $p=2$ is $(1,1,3,3,3,3,5)$. For $p\ge3$, with $m=\lceil n/2\rceil$, the prescribed values are
\[
 Q_p(n)=
 \begin{cases}
 2\min(m-1,p-1)+1,&m<p+2,\\
 2p+2\lceil(m-p-2)/2\rceil+1,&m\ge p+2,\ n\text{ odd},\\
 2p+2\lfloor(m-p-2)/2\rfloor+1,&m\ge p+2,\ n\text{ even}.
 \end{cases}
\]
Only $1\le n\le h_p$ is prescribed by this formula.

\begin{theorem}[Global positive single-coordinate family]\label{thm:positiveunit}
For every integer $p\ge2$, change only
\[
 \widetilde Q_p(2p+2)=Q_p(2p+2)+2
\]
in that complete prescribed prefix, and impose~\eqref{eq:unitrec} from $h_p+1$ onward.
The resulting sequence exists globally, with positive strictly backward parents, and satisfies
\[
 1\le\widetilde Q_p(n)\le n,\qquad
 \widetilde Q_p(n+2)-\widetilde Q_p(n)\in\{0,2\}.
\]
Its values are odd, and each parity subsequence attains every positive odd integer finitely often.

Set
\begin{equation}\label{eq:positiveunitseed}
 V_p=0010011011\,(11010001)^{p-2},\qquad |V_p|=8p-6.
\end{equation}
If $q_{V_p}$ denotes the general-word solution of Theorem~\ref{thm:unitgeneral}, then
\begin{equation}\label{eq:positiveunitcapture}
 \widetilde Q_p(n)=q_{V_p}(n-(6p-8))\qquad(n\ge14p-11).
\end{equation}
The displayed capture threshold is sufficient; no minimality is asserted.
\end{theorem}

\subsection{Independent cores and the infinite word tail}
Use the elementary words of [O]:
\[
 A_2=01,\qquad
 A_{k+1}=
 \begin{cases}S_+(A_k),&k\text{ odd},\\S_-(A_k),&k\text{ even}.\end{cases}
\]
In particular $A_3=01$, $A_4=001011$, and $A_5=0010011011$.
For $k\ge3$ define
\begin{equation}\label{eq:positiveunitfactor}
 V_{p,k}=A_{k+2}\bigl(\overline{A}_{k+1}A_k\bigr)^{p-2}.
\end{equation}
Every factor is primitive Dyck, with the indicated sign. Signed transport gives
$V_{p,k+1}=S_+(V_{p,k})$ at odd $k$ and $S_-(V_{p,k})$ at even $k$. The first word is~\eqref{eq:positiveunitseed}.

The exact clocks are
\begin{equation}\label{eq:positiveunitclock}
\begin{gathered}
 C=3p-2,\quad
 L_k=\frac{C2^k+2(-1)^k}{3},\quad
 a_k=\frac{C2^k-3-(-1)^k}{6},\\
 d_k=p-2+\left\lfloor\frac{k-1}{2}\right\rfloor,\qquad
 s_k=2a_k-d_k.
\end{gathered}
\end{equation}
Thus $s_3=7p-5$, $a_3=4p-3$, $L_3=8p-6$, and $s_4=15p-11$.
On every word block define $F,G$ by~\eqref{eq:unitodd}--\eqref{eq:uniteven}, with $U_k$ replaced by $V_{p,k}$ and the new clocks.

Here is an explicit definition of the earlier cores, independent of the recurrence:
\begin{equation}\label{eq:positiveunitbridge}
\begin{array}{c|c|c}
\text{core index }m&F(m)&G(m)\\\hline
1\le m\le p&m-1&m-1\\
m=p+1&p-1&p\\
m=p+2+t,\quad0\le t\le2p-3&p+\lceil t/2\rceil&p+\lfloor t/2\rfloor\\
m=3p&2p&2p-1\\
m=3p+1&2p&2p-1\\
m=3p+2&2p+1&2p\\
m=3p+3+4j+r&2p+1+2j+f_r&2p+1+2j+g_r
\end{array}
\end{equation}
The last row is restricted to $3p+3\le m\le s_3$, with $0\le r<4$ and
\[
 (f_0,f_1,f_2,f_3)=(0,0,0,1),\qquad
 (g_0,g_1,g_2,g_3)=(0,1,1,1).
\]
At its final point it gives $F(s_3)=G(s_3)=4p-3$, agreeing with the word definition. Reconstruct
\[
 \widetilde Q_p(2m-1)=2F(m)+1,\qquad
 \widetilde Q_p(2m)=2G(m)+1.
\]
These formulas agree with the prescribed prefix and change exactly its coordinate $2p+2$. This also checks $p=2$, where the prefix ends with the odd core value $F(4)=2$.

Every increment of either early core is zero or one, including the three exceptional rows and their joins. The word clocks obey
\[
 a_{k+1}=a_k+L_k/2,\qquad
 s_{k+1}-s_k=L_k-\1_{\{k\ {\rm even}\}},\qquad
 s_k-a_k=s_{k-1}\quad(k\ge4).
\]
Consequently the tail joins have the same property. Both cores start at zero, are unbounded, and have zero-or-one increments. This already proves positivity, the bound by $n$, the two-step law, and the asserted value coverage for the independently constructed sequence.

\subsection{A uniform bridge proof, including all boundary cases}
It remains to verify the two nested core identities~\eqref{eq:unitcoreF}--\eqref{eq:unitcoreG}. For brevity, write their four parent indices as
\[
 \alpha=m-G(m-1)-1,\quad \beta=m-F(m-1)-1,\quad
 \gamma=m-F(m),\quad \delta=m-G(m-1).
\]
The required assertions are $F(m)=G(\alpha)+G(\beta)+1$ and
$G(m)=F(\gamma)+F(\delta)$.
For $p\ge3$, the first required even-core equation is at $m=3p-3$ and the first odd-core equation is at $m=3p-2$.

The initial rows of~\eqref{eq:positiveunitbridge} give the following parent table:
\[
\begin{array}{c|rrrr|rr}
m&\alpha-p&\beta-p&\gamma-p&\delta-p&F(m)-2p&G(m)-2p\\\hline
3p-3&--&--&-1&0&--&-3\\
3p-2&0&-1&0&1&-2&-2\\
3p-1&0&0&0&1&-1&-2\\
3p&1&0&0&2&0&-1\\
3p+1&1&0&1&2&0&-1\\
3p+2&2&1&1&3&1&0
\end{array}
\]
Substitution of the core values at $p-1,\ldots,p+3$ verifies every required equation in these rows. The exceptional case $p=2$ starts with the even equation at $m=4$:
$G(4)=F(2)+F(2)=2$. From $m=5=3p-1$ onward the displayed common table applies. Thus no nonexistent $p=2$ prefix equation is assumed.

Next take $m=3p+3+4j+r\le s_3$, and write $z=p+2+2j$. Except for the one exception noted below, the parent offsets are
\[
\begin{array}{c|rrrr|rr}
r&\alpha-z&\beta-z&\gamma-z&\delta-z&f_r&g_r\\\hline
0&0&0&0&1&0&0\\
1&0&0&1&1&0&1\\
2&0&1&2&1&0&1\\
3&1&2&2&2&1&1
\end{array}
\]
All sampled indices lie in the earlier alternating row, where
$F(z+u)=p+j+\lceil u/2\rceil$ and $G(z+u)=p+j+\lfloor u/2\rfloor$.
This proves both equations by the four displayed substitutions.
At $j=r=0$, the actual second parent is $\beta=p+1$, rather than $p+2$; their $G$ values are both $p$, so the same evaluation remains valid. The endpoint $j=p-2,r=0$ is $s_3$ itself and is included.

We now verify the whole first word block, not merely its interior away from the joins. Put $s=s_3$, $a=4p-3$, and $o(t)=o_{V_p}(t)$. For $1\le t\le L_3$, $m=s+t$ has
\begin{equation}\label{eq:positiveunitparents}
\begin{array}{ll}
\alpha=3p-2+o(t-1),&
\beta=3p-3+t-o(t-1),\\
\gamma=3p-2+t-o(t),&
\delta=3p-1+o(t-1).
\end{array}
\end{equation}
For the first ten symbols, the complete check uses only the already defined cores at $3p-2,\ldots,3p+3$:
\[
\begin{array}{r|r|rrrr}
t&o(t)&\alpha-3p&\beta-3p&\gamma-3p&\delta-3p\\\hline
1&0&-2&-2&-1&-1\\
2&0&-2&-1&0&-1\\
3&1&-2&0&0&-1\\
4&1&-1&0&1&0\\
5&1&-1&1&2&0\\
6&2&-1&2&2&0\\
7&3&0&2&2&1\\
8&3&1&2&3&2\\
9&4&1&3&3&2\\
10&5&2&3&3&3
\end{array}
\]
Their $F$ offsets from $2p$ are $(-2,-1,0,0,1,1)$ and their $G$ offsets are $(-2,-2,-1,-1,0,1)$, in that index order. The right sides consequently equal $a+o(t)$ and $a+t-o(t)$. This includes the full first word when $p=2$.

For the remaining repeated pairs put
\[
 t=10+8j+r,\quad 0\le r<8,\qquad
 o(t)=5+4j+v_r,\quad
 (v_0,\ldots,v_7)=(0,1,2,2,3,3,3,3).
\]
Use $0\le j\le p-3$, together with the final endpoint $j=p-2,r=0$; $t=10$ was already checked.
With $z=3p+3+4j$, the parent table is
\[
\begin{array}{c|rrrr|r}
r&\alpha-z&\beta-z&\gamma-z&\delta-z&v_r\\\hline
0&-1&0&0&0&0\\
1&0&0&0&1&1\\
2&1&0&0&2&2\\
3&2&0&1&3&2\\
4&2&1&1&3&3\\
5&3&1&2&4&3\\
6&3&2&3&4&3\\
7&3&3&4&4&3
\end{array}
\]
Let $K=2p+1+2j$. At offsets $-1,0,1,2,3,4$, the earlier-core offsets from $K$ are
\[
\begin{array}{c|rrrrrr}
u&-1&0&1&2&3&4\\\hline
F(z+u)-K&-1&0&0&0&1&2\\
G(z+u)-K&-1&0&1&1&1&2
\end{array}
\]
whenever the entry is used. At $j=0,u=-1$ the actual $F$ offset is zero, but that entry is never sampled; only $G(z-1)$ is used. The two right sides in the parent table are therefore $2K+v_r$ and $2K+r-v_r$, precisely the prescribed child values.
All sampled indices are at most $s_3$, including the final endpoint $t=L_3$, so the table does not presuppose a later recurrence value.
This finishes the uniform bridge through $s_4=s_3+L_3$.

\begin{proof}[Completion of Theorem~\ref{thm:positiveunit}]
For every later child block, $k\ge4$, the ordinary strict-machine verification in the proof of Theorem~\ref{thm:unitgeneral} applies without alteration: the clocks satisfy the same parent-start identity, and both cores follow the same odd and even word formulas. Its endpoint verification covers both seams. The preceding bridge checks every earlier required core equation. Reconstruction therefore satisfies~\eqref{eq:unitrec} at every index after the prescribed prefix.

The independently proved bounds $1\le\widetilde Q_p(n)\le n$ ensure positive, strictly backward sequence parents. Strong induction gives uniqueness and identifies the constructed sequence with the requested perturbed recursion.

Finally $V_p$ has mass $M=4p-3$. At corresponding levels, its general-word construction has exactly the same word, length, and base height; its core start is $3p-4$ earlier than the start in~\eqref{eq:positiveunitclock}. Translating sequence indices by $6p-8$ proves~\eqref{eq:positiveunitcapture} for all $n\ge2s_3-1$. This is an infinite equality derived from the construction, not a conclusion from finite matching.
\end{proof}

\subsection{Gaussian profiles, reflected words, and a sharp envelope}
\begin{theorem}[Gaussian convergence after the positive edit]\label{thm:positiveunitGaussian}
Put
\[
 (w_0,\ldots,w_{2p-4})=(4,2,1,2,1,\ldots,2,1),\quad
 W=3p-2,\quad \rho_i=w_i/W.
\]
For $p=2$ this is the single weight $4$, with normalized weight one.
Let $\mathcal H_\rho$ be the signed Gaussian profile in~\eqref{eq:newGaussianprofile}. The modified words satisfy
\[
 \left\|\frac{\sqrt{k}}{L_k}h_{V_{p,k}}(L_k\,\cdot)-\mathcal H_\rho\right\|_\infty
 \longrightarrow0.
\]
For $n_{k,r}(x)=2(s_k+\lfloor L_kx\rfloor)-r$, $r=0,1$, the actual sequence satisfies, uniformly on $[0,1]$,
\[
 (-1)^{k+1+r}\frac{\sqrt{k}}{L_k}
 \left(\widetilde Q_p(n_{k,r}(x))-\frac{n_{k,r}(x)}2\right)
 \longrightarrow\mathcal H_\rho(x).
\]
In particular $\widetilde Q_p(n)=n/2+O_p(n/\sqrt{\log n})$.
At every natural word level $k\ge3$ there are exactly $2p-3$ primitive signed arches, compared with $2p-1$ for the unedited $Q_p$ family.
\end{theorem}
\begin{proof}
The elementary lengths are $\ell_k=(2^k+2(-1)^k)/3$. Factorization~\eqref{eq:positiveunitfactor} therefore gives limiting widths $4,2,1,\ldots,2,1$. Each fixed-offset elementary factor has the uniform Gaussian limit proved in [O], or in Lemma~\ref{lem:unitprimitiveGaussian}. The finite concatenation, its moving joins, and the bounded clock corrections are handled exactly as in Theorem~\ref{thm:unitGaussian}. Its reconstruction argument also proves the direct sequence limit. Primitivity of all factors proves the exact arch count.
\end{proof}

There is an exact explanation for the reversed arrangement. Write $\operatorname{rc}(P)$ for reversal followed by bitwise complementation. The elementary words satisfy $\operatorname{rc}(A_k)=A_k$. For $p\ge3$, the ordinary word of parameter $p-1$ is
$U_{p-1,k}=(A_k\overline A_{k+1})^{p-2}A_{k+2}$, and hence
\[
 V_{p,k}=\operatorname{rc}(U_{p-1,k}),\qquad
 h_{V_{p,k}}(t)=h_{U_{p-1,k}}(L_k-t).
\]
Its core start is one index earlier than that ordinary parameter-$p-1$ start.
The statement is a blockwise reflection; it does not assert pointwise equality with the original $Q_{p-1}$ sequence.

\begin{center}
\begin{tabular}{ccll}
\toprule
$p$&Edited coordinate&Arch count before / after&New width ratio\\
\midrule
2&$q(6)\mathrel{+}=2$&$3\ /\ 1$&$1$\\
3&$q(8)\mathrel{+}=2$&$5\ /\ 3$&$4:2:1$\\
4&$q(10)\mathrel{+}=2$&$7\ /\ 5$&$4:2:1:2:1$\\
\bottomrule
\end{tabular}
\end{center}

\begin{corollary}[Sharp relative-error constant]\label{cor:positiveunitenvelope}
For each fixed $p\ge2$,
\[
 \limsup_{n\to\infty}\sqrt{\log_2 n}\,
 \left|\frac{\widetilde Q_p(n)}n-\frac12\right|
 =\frac{\beta_p}{2},
\]
where $\beta_p>0$ is the unique solution of
\begin{equation}\label{eq:positiveunitbeta}
 \beta_p\left(\frac{3p-2}{4}+\Phi(-\beta_p)\right)=\varphi(\beta_p).
\end{equation}
As $p\to\infty$, these fixed-$p$ constants satisfy
$\beta_p/2\sim2/(3p\sqrt{2\pi})$.
\end{corollary}
\begin{proof}
On a natural block, $n=2L_k(1+x)+O_p(k)$ and $\log_2n=k+O_p(1)$. The uniform sequence limit makes the sharp constant
$\max_{[0,1]}|\mathcal H_\rho(x)|/[2(1+x)]$.
On arch $i$, write $C_i=\sum_{j<i}w_j$ and $x=(C_i+w_it)/W$. Its contribution is
\[
 \frac{J(t)}{2(A_i+t)},\qquad A_i=\frac{W+C_i}{w_i}.
\]
The first arch has $A_0=W/4$; all later weights are at most two and have $C_i\ge4$, so their $A_i$ are strictly larger. The maximum therefore lies uniquely in the first arch. Differentiation, with $t=\Phi(-\beta)$, gives~\eqref{eq:positiveunitbeta} and maximum $\beta/2$.
The function $\varphi(\beta)-\beta\Phi(-\beta)-A_0\beta$ has derivative $-\Phi(-\beta)-A_0<0$, is positive at zero, and tends to minus infinity; this proves uniqueness. For large $p$, $\beta_p\sim\varphi(0)/A_0$, giving the stated asymptotic. The limit in $n$ is taken for each fixed $p$ first.
\end{proof}

Thus a single prescribed increase by two changes both the persistent arch count and the sharp relative-error amplitude. The original family has envelope asymptotic $1/(3p\sqrt{2\pi})$ from [O]; the modified family's constants are asymptotically twice as large, although it has two fewer arches. The large leading arch has moved to the beginning of each natural block.

\section{Further questions}
The results separate three kinds of information carried by initial
data. The full word is recoverable under the canonical maps. The
Gaussian limit remembers only ordered sign-group widths. Equality of
the generated tail, with the final lag window fixed, is governed by a
finite graph. A positive change can preserve the asymptotic scale
while moving between width classes and, for delays $(3,6)$, leaving
the canonical word family permanently.

Two questions arise directly from the proofs. First, the buffered
comparison for the modified family gives no explicit convergence
exponent. A useful rate would require quantitative control of the
interior lower bound and of the affine parts of the barriers as their
parameters approach zero. Second, the graph criterion is exact for
each seed, but a uniform description of its unpinned bipartite
components is not known. Determining whether every such component
is isolated would turn the algorithmic stability test into a closed
formula.

The unit-delay capture theorem suggests a broader classification of
edits admitting finite bridges into explicit word orbits. The delayed
positive family shows why that classification cannot consist only of
canonical captures. A satisfactory theory must also allow persistent
changes of the word maps themselves. Negative edits and other delays
raise additional continuation problems; the present arguments make
no global claim for those cases.

\paragraph{AI-Disclosure}
The author used OpenAI's ChatGPT for help in language editing,
LaTeX restructuring, mathematical explorations, and the preparation of
verification scripts. The author assumes full responsibility for the
mathematical statements, proofs, computations, references, and final
presentation.

\appendix
\section{The ordinary one-step Gaussian comparison}\label{app:comparison}
This appendix records the quantitative comparison from
\cite[Lemmas~5.3--5.4]{delayed}, with the parent length written as $L$.
Its hypotheses apply to any Dyck seed, not only the elementary seed
used there. The extension in Section~\ref{sec:gaussian} is the
seed-dependent initialization, while Section~\ref{sec:positivegaussian}
modifies the comparison itself to accommodate boundary surgery.
\subsection{Elementary barriers with controlled geometry}
Fix $0<\eta\le1/16$. The upper barrier is
\[
 f_\eta(x)=(1+2\eta)J\left(\frac{x+\eta}{1+2\eta}\right),
 \qquad -\eta/2\le x\le1+\eta/2.
\]
For the lower barrier put $s=1-4\eta$, $z=-\Phi^{-1}(\eta)$,
$x_\eta=2\eta+s\eta$, and $v=sJ(\eta)$. Define the symmetric function
\begin{equation}\label{eq:affine-lower}
 g_\eta(x)=
 \begin{cases}
 v+z(x-x_\eta),&x\le x_\eta,\\
 sJ((x-2\eta)/s),&x_\eta\le x\le1-x_\eta,\\
 g_\eta(1-x),&x\ge1-x_\eta.
 \end{cases}
\end{equation}
The third line refers to the first line at the reflected point.
The derivatives match at both joins. Thus $g_\eta$ is concave and
$C^1$, with locally bounded second derivative, equal to $-1/g_\eta$
in the curved middle and zero in the affine ends.

\begin{lemma}[Quantitative barrier bounds]\label{lem:rate-barriers}
On their indicated domains the barriers satisfy
\[
 \eta/4\le f_\eta\le1,\quad |f'_\eta|,|g'_\eta|\le2/\eta,
 \quad 0\le(g_\eta)_+\le1,\quad v\ge\eta/2.
\]
The positive support of $g_\eta$ is contained in $[\eta,1-\eta]$.
Moreover
\begin{equation}\label{eq:barrier-approx}
 \norm{f_\eta-J}\le3\sqrt\eta,\qquad
 \norm{(g_\eta)_+-J}\le3\sqrt\eta.
\end{equation}
Where $0<g_\eta(x)\le v/2$, the distance from $x$ to a nonaffine
part is at least $\eta^2/8$.
\end{lemma}
\begin{proof}
Concavity gives $J(t)\ge2J(1/2)t$ for $t\le1/2$.
For a standard normal variable $Z$, integration gives
$J(t)=-\mathbb E[Z\1_{\{Z\le\Phi^{-1}(t)\}}]$; Cauchy--Schwarz
therefore gives $J(t)\le\sqrt{t(1-t)}$. Symmetry and concavity then
imply the modulus bound $|J(x)-J(y)|\le\sqrt{|x-y|}$.
These estimates prove the bounds on $f_\eta,v$, and the approximation
estimates after the displayed affine coordinate changes. In the
lower tails $x\le x_\eta\le3\eta$, both relevant positive heights
are at most $\sqrt{3\eta}$; in the middle the argument change is at
most $3\eta$ and the vertical scaling error at most $4\eta J(1/2)$.

A normal quantile whose tail probability is $t$ is at most $t^{-1/2}$
in absolute value, by the second-moment bound. This proves the stated
coarse derivative bounds. Also $z\ge1$ for $\eta\le1/16$ and
integration by parts in the normal tail gives
\[
 \frac{J(\eta)}z\le\eta(1+z^{-2})\le2\eta.
\]
The left zero of $g_\eta$ is
$x_\eta-v/z\ge2\eta-s\eta\ge\eta$. Reflection treats the right zero.
Finally the affine distance from height at most $v/2$ to height $v$
is at least $v/(2z)\ge\eta^2/8$.
\end{proof}

\subsection{A one-step comparison using curvature bounds}
\begin{lemma}[Explicit one-step threshold]\label{lem:rate-step}
Let $0<\epsilon\le1/4$, $0<\eta\le1/16$, and
\[
 D\ge D_0:=2^{30}\epsilon^{-2}\eta^{-4},\qquad L\ge D^3.
\]
Let $u_k(x)=h_P(Lx)/L$ for a Dyck parent $P$ of length $L$, and let $u_{k+1}$ be its normalized child height. Either
transducer has the implications
\begin{align*}
 u_k\le\frac{(1+\epsilon)f_\eta}{\sqrt D}
 &\ \Longrightarrow\
 u_{k+1}\le\frac{(1+\epsilon)f_\eta}{\sqrt{D+1}},\\
 u_k\ge\frac{(1-\epsilon)g_\eta}{\sqrt D}
 &\ \Longrightarrow\
 u_{k+1}\ge\frac{(1-\epsilon)g_\eta}{\sqrt{D+1}}.
\end{align*}
All comparisons are on the internal word grids.
\end{lemma}
\begin{proof}
Write $\gamma=1\pm\epsilon$, $a=\gamma D^{-1/2}$ and
$b=\gamma(D+1)^{-1/2}$. We use the exact identity
\[
 y=\frac{u_k(x+d)+u_k(x-d)}2,\qquad d=y+e,\qquad |e|\le L^{-1}.
\]
The following consequences of the threshold will be used explicitly:
\begin{equation}\label{eq:rate-budget}
 \frac1{\sqrt D}\le\frac{\epsilon\eta^2}{2^{15}},\quad
 \theta:=\frac{24}{\eta^2\sqrt D}\le\frac{3\epsilon}{4096}<\frac12,
 \quad \frac3{\sqrt D}<\frac{\eta^2}{8},\quad D\ge\frac{16}{\epsilon}.
\end{equation}
Endpoint children and parents have height zero. The upper bound there is positive,
and the lower bound is nonpositive because the positive support of
$g_\eta$ lies in $[\eta,1-\eta]$. For an external parent, the only
possibility is $x+d=1+L^{-1}$ and $u_k(x+d)=-L^{-1}$.
This value satisfies the upper comparison with the extended positive
function $f_\eta$, since $L^{-1}<\eta/2$.
For the lower comparison its child has $y=1-x$.
If $g_\eta(x)>0$, then $y\ge\eta>b g_\eta(x)$; if
$g_\eta(x)\le0$, nonnegativity of the child suffices.
Thus an external parent cannot cause a lower failure.

Suppose first that an upper failure $y>b f_\eta(x)$ occurs.
The parent comparison and $f_\eta\le1$ give $y\le a\le2/\sqrt D$.
For a lower failure $0\le y<b g_\eta(x)$, we also have
$y\le2/\sqrt D$. Hence $|d|\le3/\sqrt D$ in either case.
If $0<g_\eta(x)\le v/2$, the lower sampling segment lies entirely
in one affine part by \eqref{eq:rate-budget} and
Lemma~\ref{lem:rate-barriers}. Its average is $g_\eta(x)$, so the
parent comparison gives $y\ge a g_\eta(x)>b g_\eta(x)$.
This excludes the small positive heights, including heights arbitrarily
close to a support endpoint.

In the remaining lower case, $g_\eta(x)\ge v/2\ge\eta/4$;
the upper case always has $f_\eta(x)\ge\eta/4$.
The derivative bound gives relative variation at most $\theta$ along
the sampling segment. In particular that segment stays positive in
the lower curved case. Twice integrating the second derivative gives
\begin{align*}
 \frac{f(x+d)+f(x-d)}2
 &\le f(x)-\frac{d^2}{2f(x)(1+\theta)},\\
 \frac{g(x+d)+g(x-d)}2
 &\ge g(x)-\frac{d^2}{2g(x)(1-\theta)}.
\end{align*}
For the second inequality, $g''$ equals either $0$ or $-1/g$
almost everywhere on the segment. The first derivative is continuous
at each tangent join, so integration introduces no jump term.

In the upper case, $b f(x)>L^{-1}$: indeed $b\ge D^{-1/2}/2$,
$f(x)\ge\eta/4$, $L^{-1}\le D^{-3}$, and
$\eta D^{5/2}>8$ by \eqref{eq:rate-budget}.
Consequently $y\mapsto(y-L^{-1})^2$ is increasing over the
possible failure range, and
\[
 d^2\ge b^2 f(x)^2-2b f(x)L^{-1}.
\]
In the lower case, $|d|\le b g(x)+L^{-1}$, so
\[
 d^2\le b^2g(x)^2+2b g(x)L^{-1}+L^{-2}.
\]
Combining these inequalities with the parent comparisons yields
\[
 y\le a f(x)(1-b^2/2+E_+),\qquad
 y\ge a g(x)(1-b^2/2-E_-),
\]
where both errors are nonnegative and bounded by
\begin{align*}
 \max(E_+,E_-)
 &\le b^2\theta+\frac{2b}{qL}+\frac1{q^2L^2}\\
 &\le \frac{96}{\eta^2D^{3/2}}
       +\frac{16}{\eta D^{7/2}}+\frac{16}{\eta^2D^6}
 \le\frac{128}{\eta^2D^{3/2}}\le\frac{\epsilon}{256D},
\end{align*}
with $q=f(x)$ or $g(x)$ as applicable. For the penultimate inequality,
divide by $\eta^{-2}D^{-3/2}$ and use
$96+16\eta/D^2+16/D^{9/2}\le113<128$.

Finally, for $t=1/D\le1$ Taylor's theorem for $(1+t)^{-1/2}$
gives
\[
 \frac ba-(1-b^2/2)=\frac{\gamma^2-1}{2D}+r_D,
 \qquad |r_D|\le2D^{-2}.
\]
For $\gamma=1+\epsilon$ the main term is at least $\epsilon/D$;
for $\gamma=1-\epsilon$ its absolute value is at least
$7\epsilon/(8D)$. Since $2D^{-2}\le\epsilon/(8D)$,
the expression has the required sign and absolute value at least
$3\epsilon/(4D)$. This is larger than either error bound.
The upper inequality therefore gives $y<b f(x)$ and the lower one
gives $y>b g(x)$, contradicting the respective failure. The argument
uses only $|e|\le L^{-1}$ and the stated external-parent case, and
therefore covers both phases and either transducer.
\end{proof}

\section{Reproducibility and proof dependencies}\label{sec:checks}
The reproducibility archive
\href{https://doi.org/10.5281/zenodo.24091046}{doi:10.5281/zenodo.24091046}
contains this manuscript, its \LaTeX\ sources,
the figure data and their generators, exact-check programs, execution
reports. All numerical programs use
only Python's standard library. The command
\begin{verbatim}
python reproduce.py --figures
\end{verbatim}
executes the finite checks and regenerates both figures.
Assertions must be enabled; the runner
rejects Python's optimization mode. The archive README gives the
build and checksum commands.

\subsection{Two independent constructions}
The principal checks construct a sequence from its word cores and
compare it with direct recurrence iteration from the prescribed prefix.
They test every generated value, the parent bounds, and the relevant
residue-step laws up to the stated cutoff. The programs for positive
changes also check the core equations and the initial bridge separately.
Thus equality of two implementations is checked beyond a plot or a
sampled set of values.

\begin{center}
\begin{tabular}{lrrr}
\toprule
Family&Seeds or parameters&Cutoff&Direct updates\\
\midrule
Delayed general words&351&12,000&4,163,085\\
Delayed positive changes&638&20,000&12,655,602\\
Unit-delay general words&637&12,000&7,619,978\\
Unit-delay positive changes&$2\le p\le128$&20,000&2,491,357\\
Unit-delay positive changes&$p=2,3,7$&1,048,576&3,145,675\\
\bottomrule
\end{tabular}
\end{center}
The first and third rows enumerate every seed in their respective
domains of length at most twelve; the second enumerates every delayed
positive-edit seed of length at most fourteen. The delayed positive
checks additionally test 12,672,828 reduced core equations, 105,036
individual machine-count identities, and two longer examples through
$1,048,576$.

The structural Gaussian audit verifies group separation, the marked
insertion, affine clocks, and eventual bulk positivity. A separate
implementation of the ordinary machines checks all 2,055 nonempty
Dyck words of length at most sixteen, including 124,168 exact
head/height identities and rational parabolic-coefficient inequalities.
For the unit-delay shifted identity, 130 primitive-seed/phase orbits
give 42,120 checked prefixes and 2,218 external-parent cases.
Deterministic supplementary tests include 22 delayed seeds with
masses up to 64. Complete outputs and counts are retained in the archive.
A further exact check verifies the worked example in
Section~\ref{sec:workedexample} through sequence index $400$ and
modified odd-word level $j=4$, including its recurrence evaluations
and affine width formula.

The sampled profile errors in the figures are evaluated on a fixed
grid and are not certified suprema. Finite checks support the
algebraic formulas and implementation; global continuation follows
from the strict-machine and core proofs, and convergence follows
from the comparison arguments.

\subsection{Logical and bibliographical dependencies}
The delayed construction uses the strict maps and signed transport
of \cite{delayed}, proved here in Lemma~\ref{lem:strictmaps}.
The core substitutions are included in the proof of
Theorem~\ref{thm:existence}. Sign-group stabilization then supplies
the positivity needed for the arbitrary-seed Gaussian initialization.
Appendix~\ref{app:comparison} records the inherited ordinary
comparison; the new seed-dependent bounds give
Theorem~\ref{thm:gaussian}. The tail graph depends only on the
core clocks and monotone parent rays, not on that limit theorem.

For positive delayed changes, modified-word closure precedes the
four-core construction. The global theorem and the boundary-map
Gaussian theorem are proved separately, and are combined only in
Theorem~\ref{thm:positiveGaussian}. In particular, neither finite
survival nor the limiting width law is used as a proof of Gaussian
convergence.

The unit-delay strict maps and shifted-height comparison come from
\cite{odd}; Section~\ref{sec:unitdelay} specifies their hypotheses
and supplies the arbitrary-seed initialization and width arithmetic.
The exact bridge in Section~\ref{sec:positiveunit} establishes the
positive-edit capture for every parameter. Its Gaussian conclusion
also follows directly from the elementary word limits of \cite{odd}
and the explicit factorization, independently of the general
primitive-seed extension.

Table~\ref{tab:resultsdependencies} summarizes these dependencies
and distinguishes the inherited tools from the additional conclusions.

\end{document}